\documentclass[12pt,oneside,a4paper]{amsart}

\usepackage[T1]{fontenc}
\usepackage{lmodern,microtype}
\usepackage[english]{babel}

\usepackage[margin=20mm]{geometry}
\usepackage{enumitem,graphicx,xcolor}
\usepackage[pdfusetitle,pdfdisplaydoctitle,bookmarksopen,hidelinks]{hyperref}

\newtheorem{thm}{Theorem}[section]
\newtheorem{lem}[thm]{Lemma}
\newtheorem{cor}[thm]{Corollary}
\newtheorem{prop}[thm]{Proposition}
\newtheorem{hypothesis}[thm]{Hypothesis}

\numberwithin{equation}{section}

\newcommand{\bigconv}{\mathop{\scalebox{2}{$\ast$}}\limits}
\newcommand{\supp}{\operatorname{supp}}
\newcommand{\bunderline}[1]{\underline{#1\mkern-4mu}\mkern4mu }

\title[Twisted Correlations of Zeta Zeros]{Twisted Correlations of Zeta Zeros}

\author{Alessandro Fazzari}
\address{Dipartimento di Matematica, Universit\`a di Genova, Via Dodecaneso 35, 16146 Genova, Italy}
\email{alessandro.fazzari@unige.it}

\author{Maxim Gerspach}
\address{Department of Mathematics, University of Goettingen, Bunsenstr. 3-5, 37073 Goettingen,
Germany}
\email{maxim.gerspach@mathematik.uni-goettingen.de}

\date{\today}

\begin{document}

\begin{abstract}
    We consider the $n$-level correlations of the zeros of the Riemann zeta function twisted by $q^{\frac{i}{n} (\gamma_1+\dots+\gamma_n)}$, for a real twist $q > 0$.
    Given a test function with restricted Fourier support, we show that the asymptotic behavior of these twisted correlations depends on the arithmetic of $q$. 
    For $q=\frac ab$ with $(a,b)=1$ and $\omega(a)+\omega(b)\le n$, we obtain an asymptotic formula whose main term is expressed in terms of the correlation functions of the GUE. Specifically, it is a sum of sine-kernel determinants of dimension at most $n-\omega(a)-\omega(b)$, integrated against transforms of the test function that depend on the prime factorization of $q$.
    If $\omega(a)+\omega(b)>n$, or if $q$ is irrational and satisfies a Diophantine condition, the twisted correlations satisfy a power-saving bound. 
    Our results are uniform in $q$ and do not rely on the Riemann hypothesis; in the special cases $q=1$ and $n=1$, they recover the classical results of Rudnick--Sarnak and (in a smoothed form) of Landau and Gonek, respectively.
\end{abstract}

\maketitle

\section{Introduction}

\subsection{Framework}

The local statistics of the nontrivial zeros $\rho=\frac12+i\gamma$ of the Riemann zeta function are expected to agree with those of the eigenvalues of large random Hermitian matrices from the Gaussian Unitary Ensemble (GUE). 
In this analogy, both the zeros and the eigenvalues are normalized to have mean spacing 1; since there are roughly $N(T):=\frac{T}{2\pi}\log T$ zeros up to height $T$, this amounts to considering the normalized zeros $\tilde\gamma := \frac{\log T}{2\pi}\gamma$.

This connection between zeta zeros and random matrix theory goes back to the seminal work of Montgomery~\cite{Montgomery1}, who showed, assuming the Riemann hypothesis (RH), that the pair correlation of the zeros agrees with the GUE prediction for test functions whose Fourier transform is supported in $(-1,1)$. 
Strong numerical evidence to support this picture was later provided by Odlyzko~\cite{Odlyzko}.
Hejhal~\cite{Hejhal1} computed the triple correlation, again for restricted Fourier support and assuming RH.

A major step was taken by Rudnick and Sarnak~\cite{RS1}, who computed the $n$-level correlations for every $n\ge2$, for test functions whose Fourier transform is supported in $\sum_j|\xi_j|<2$. 
They showed that these are given by sine-kernel determinants~\cite{Dyson}, the $n$-level correlation functions of the GUE, defined in~\eqref{eq:Wc} below.
Their result also holds for the zeros of more general $L$-functions, in a range that shrinks as the degree increases.
Moreover, in its smoothed form, it does not require RH. 

We refer the reader to Katz and Sarnak~\cite{KS99, KS99book} for a broader discussion of the random matrix theory philosophy, including low-lying zeros in families of $L$-functions~\cite{IwaniecLuoSarnak, Rubinstein}. Random matrix theory has also led to precise conjectures for the moments of $\zeta$ and other $L$-functions, starting with the work of Keating and Snaith~\cite{KS1, KS2}, and continuing in many subsequent papers; see e.g.\ \cite{CFKRS, GHK} and the references therein.

When the zeros are twisted by oscillating factors, the arithmetic of the twist comes into play. 
The classical example is Landau's formula~\cite{Landau}: for fixed $x>1$,
$$\sum_{0<\Im(\rho)\le T} x^{i\gamma}
  = -\frac{T}{2\pi}\frac{\Lambda(x)}{\sqrt{x}} + O(\log T),$$
where $\Lambda$ is the von Mangoldt function, with the convention that $\Lambda(x)=0$ for non-integer $x$.
This formula shows that summing the oscillating factors $x^{i\gamma}$ over the roughly $N(T)$ zeros up to height $T$ produces considerable cancellation. 
In fact, the main term survives only when $x$ is a prime power: heuristically, the zeros ``detect'' the prime powers.
A version of Landau's formula that is uniform in $x$ is
due to Gonek~\cite{Gonek1,Gonek84}, and it has become a standard tool in analytic number theory, for instance in the study of discrete moments of $\zeta$.

Such twists were applied to pairs of zeros in~\cite{FaG1}, where the authors formulated a conjecture describing how prime powers interact with Montgomery's pair correlation function, and proved it in a restricted range~\cite[Proposition~1.7]{FaG1}.
This conjecture was then used to obtain conditional asymptotic formulas, including lower-order terms, for the third moments of the real and imaginary parts of $\log\zeta(\frac12+it)$.

In this paper, we twist the $n$-level correlations of Rudnick and Sarnak in the same way as Landau's formula twists the sum over the zeros: we study the $n$-level correlations weighted by $q^{\frac in(\gamma_1+\dots+\gamma_n)}$, for a real number $q>0$. 
This contains both settings: $q=1$ gives the correlations of Rudnick and Sarnak, and $n=1$ a smoothed form of Landau's sum (which is really a version of the explicit formula).
Our main result, Theorem~\ref{MainTheorem}, shows that a main term can only arise when $q=\frac ab$ (in lowest terms) is rational and $ab$ has at most $n$ distinct prime factors, confirming that the behavior of the twisted correlations depends on the arithmetic of $q$. 
In all other cases, the twisted correlations are smaller than $N(T)$ by a power of $T$, subject in the irrational case to a Diophantine condition on $q$.
Moreover, when present, the main term has a hybrid structure: some of the $n$ zeros behave as in the work of Rudnick and Sarnak, producing lower-dimensional GUE correlation functions, while the remaining ones ``detect'' the prime factors of $q$, as in Landau's formula.

\subsection{The twisted correlations}

We now introduce our main object, the twisted $n$-level correlation of the zeros of $\zeta$. Throughout, $n\in \mathbb N$ is fixed and $q\ge1$ is a real number; the case $q<1$ follows by complex conjugation.
Moreover, we write $$ L:=\frac{\log q}{\log T}.$$

As in Rudnick--Sarnak \cite{RS1}, the zeros are weighted by functions $h_j(r)=\int_{\mathbb R}g_j(u)e^{iru}\,du$ with $g_j\in C_c^{\infty}(\mathbb R)$, $1\le j\le n$; we write $\mathbf h=(h_1,\dots,h_n)$ and $k(\mathbf h):=\int_{\mathbb R}h_1(r)\cdots h_n(r)\,dr$. Given $\phi\in C_c^{\infty}(\mathbb R^n)$, the correlation is defined in terms of the test function
\begin{equation}\label{30mar.1}
    f(x) := \int_{\mathbb R^n}\phi(\xi)\,\delta(\xi_1+\dots+\xi_n)\,e(-x\cdot\xi)\,d\xi,
\end{equation}
where $e(x):=e^{2\pi i x}$.
The function $f$ is invariant under the translations $x\mapsto x+(t,\dots,t)$ for any $t\in\mathbb R$, and it therefore only depends on the differences $x_j-x_k$; moreover, it tends to $0$ rapidly as $|x| \to \infty$ in the hyperplane $x_1+\dots+x_n=0$. These are the conditions \textbf{TF2} and \textbf{TF3} of \cite{RS1}. 
We define the \emph{twisted $n$-level correlation}
\begin{equation}\label{25nov.4}
    R_n^{(q)}(f,T) := \sum_{\substack{\gamma_1, \dots, \gamma_n \\ \text{distinct}}} h_1 \left( \frac{\gamma_1}{T} \right) \cdots h_n \left( \frac{\gamma_n}{T} \right)  q^{i \frac{ \gamma_1 + \dots + \gamma_n}{n}} f \left( \frac{\log T}{2 \pi} \gamma_1,\dots, \frac{\log T}{2 \pi} \gamma_n \right).
\end{equation}
Here the nontrivial zeros $\frac12+i\gamma$ of $\zeta$ are listed with multiplicity, and the sum is over $n$-tuples of distinct entries of this list; in particular, a multiple zero may occur several times in a tuple.
Our arguments do not use RH; the summands make sense for complex $\gamma$, since $h_j$ and $f$ are entire.
For $q=1$, this is the $n$-level correlation of Rudnick and Sarnak \cite{RS1}. For $n=1$, where $f$ is the constant $\phi(0)$, it is a smoothed version of the sum $\sum_\gamma q^{i\gamma}$ studied by Landau \cite{Landau} and Gonek \cite{Gonek1, Gonek84}. Note that the twist only depends on the mean $\frac1n(\gamma_{1}+\dots+\gamma_{n})$ of the $\gamma_j$, whereas $f$ only depends on their differences. 

As in Rudnick--Sarnak, the asymptotics of the $n$-level correlations can be computed for test functions with restricted Fourier support. In our setting, the arithmetic of $q$ also plays a role. If $q=\frac ab$ is rational and written in its lowest terms, the admissible Fourier support depends on the product $ab$. 
For irrational $q$, it depends only on the size of $q$, but we need in addition a Diophantine condition on rational approximations to $q$ with small denominators.

Since $\phi$ and $f$ are related by Fourier transform, the twist can be absorbed by a translation on the
Fourier side: by \eqref{30mar.1}, the substitution $\xi\mapsto\xi+(\frac Ln,\dots,\frac Ln)$
cancels the factor $q^{i(\gamma_1+\dots+\gamma_n)/n}$, at the cost of shifting $\phi$ and of moving the constraint
$\xi_1+\dots+\xi_n=0$ to $\xi_1+\dots+\xi_n=-L$ (see \eqref{30mar.3} below). It is then convenient to introduce
\begin{equation}\label{25nov.2}
    \phi^{(q)}(\xi) := \phi \Big (\xi_1 + \frac{L}{n}, \dots, \xi_n + \frac{L}{n} \Big),
\end{equation}
and to impose the support condition directly on $\phi^{(q)}$, rather than on $\phi$ itself.

We therefore make the following assumption.

\begin{hypothesis}\label{K-supportCondition}
    Fix $\delta>0$. Let $q\geq 1$ and $\phi \in C^{\infty}_c(\mathbb R^n)$ be such that
    \begin{equation}\label{K-supportCondition1}\tag{K1}
        \supp (\phi^{(q)}) \subseteq K(\sigma):=\Big\{\xi \in \mathbb R^n : \sum_{j=1}^n|\xi_j|\le \sigma\Big\}
    \end{equation}
    for some $\sigma > 0$. 
    \begin{enumerate}[label=(\roman*)]
        \item If $q = \frac{a}{b}$ is rational with $(a,b)=1$, we assume that
    \begin{equation}\label{K-supportConditionRat}\tag{K2}
        \sigma \leq 2 - \frac{\log (ab)}{\log T} -\delta.
    \end{equation}
    \item If $q$ is irrational, we suppose that
    \begin{equation}\label{K-supportConditionIrr1}\tag{K3}
            \sigma \leq 2-L-\delta 
    \end{equation}
    and, denoting by $\omega(m)$ the number of distinct prime factors of $m$,
    \begin{equation}\label{K-supportConditionIrr2}\tag{K4}
        \Big|\log\frac{M}{qN}\Big| \geq T^{-1+\delta/2} \quad \text{for all } M,N\in\mathbb N \text{ with } \omega(MN)\leq n \text{ and } N\leq T^{\delta/6}.
    \end{equation}
    \end{enumerate}
\end{hypothesis}

We remark that condition~\eqref{K-supportCondition1} is for example implied by the support condition
$ \supp \phi \subseteq K ( \sigma - L )$
for the same $\sigma$ by using the triangle inequality.  
Moreover, we may always assume $\sigma\geq L$: otherwise $\phi$ vanishes on the hyperplane $\xi_1+\dots+\xi_n=0$, and $f$ is identically $0$. 

We note further that if $q$ is fixed and irrational, and its irrationality measure 
$$\mu(q) 
:= \sup \Big\{ \mu \in\mathbb R : \Big| q- \frac{u}{v} \Big| < v^{-\mu} \text{ for infinitely many coprime pairs } (u,v) \in \mathbb Z\times \mathbb N\Big\}$$
satisfies $\mu(q)< \frac{6}{\delta} - 3$,
then \eqref{K-supportConditionIrr2} holds when $T$ is sufficiently large. To see this, we may suppose that $M, N$ satisfy $\frac{M}{qN} \in [1/2,2]$ and $N \le T^{\delta/6}$, in which case
$$ \Big|\log\frac{M}{qN}\Big| \gg_q \Big| q - \frac{M}{N} \Big| \gg_{q,\varepsilon} N^{-\mu(q)-6 \varepsilon/\delta} \gg T^{-\delta \mu(q)/6 - \varepsilon} \gg T^{-1+\delta/2+\varepsilon} $$
for sufficiently small $\varepsilon = \varepsilon(q,\delta) > 0$. 
In particular, since $\mu(q)=2$ for almost every $q$ by Khinchin's Theorem \cite{Khintchine1924}, \eqref{K-supportConditionIrr2} holds for each such $q$ whenever $\delta<6/5$ and $T$ is sufficiently large.

\subsection{Statement of the main result}

For rational $q=\frac ab$, the main term in the asymptotics for the twisted correlations involves arithmetic transforms $f_c^{(q)}$ of $f$ with $0\le c\le n$, which we now define. For $z\in\mathbb R^n$, $m\in\mathbb N$ and $y\in\mathbb R$, let
$$q^{(z)}:=q^{\frac{2\pi i}{n\log T}(z_1+\dots+z_n)}
\qquad \text{ and } \qquad \Lambda_y(m):=-\frac{\Lambda(m)}{\log T}\,m^{-2\pi iy/\log T}. $$
Also, for a finite collection $(y_A)_A$ of real numbers, we write
$$ \bigconv_{A}\Lambda_{y_A}(a):=\sum_{a=\prod_A m_A}\ \prod_A\Lambda_{y_A}(m_A) $$
for the Dirichlet convolution of the functions $\Lambda_{y_A}$ evaluated at $a$; the empty convolution equals $1$ at $a=1$ and $0$ otherwise. 
For a finite set $A$, we denote by $\Pi(A)$ the set of partitions of $A$, i.e.\ of collections $[F_1,\dots,F_\nu]$ of non-empty, pairwise disjoint blocks with union $A$, the order of the blocks being irrelevant; by convention, $\Pi(\emptyset)$ consists only of the empty partition. We write $\nu(\bunderline F):=\nu$ for the number of blocks of $\bunderline F$, and $\Pi_n$ for $\Pi(\{1,\dots,n\})$.
We also denote by $\Pi^*(A)$ the set of ordered triples $(A_1,A_2,A_3)$ of pairwise disjoint, possibly empty, subsets of $A$ whose union is $A$ (i.e.\ of partitions of $A$ into three labeled, possibly empty, parts), and write $\Pi^*_n$ for $\Pi^*(\{1,\dots,n\})$.
For a partition $\bunderline F$ of a finite set, let
$$ \mu(\bunderline F):=\prod_{F\in\bunderline F}(-1)^{|F|-1}(|F|-1)! $$
be the M\"obius function of the lattice of set partitions.

Given $(\mathcal A,\mathcal B,\mathcal C)\in\Pi^*_n$ with $|\mathcal C|=c$, partitions $\bunderline F_{\mathcal A}\in\Pi(\mathcal A)$ and $\bunderline F_{\mathcal B}\in\Pi(\mathcal B)$, and variables $y=\big((y_A)_{A\in\bunderline F_{\mathcal A}},(y_B)_{B\in\bunderline F_{\mathcal B}}\big)$ and $x=(x_\ell)_{\ell\in\mathcal C}$, let $z=z(y,x)\in\mathbb R^n$ be the point with
$$ z_\ell=
\begin{cases}
    y_A &\text{if } \ell\in A \text{ for some } A\in\bunderline F_{\mathcal A},\\
    y_B &\text{if } \ell\in B \text{ for some } B\in\bunderline F_{\mathcal B},\\
    x_\ell &\text{if } \ell\in\mathcal C.
\end{cases}$$
In other words, the coordinates whose indices lie in the same block are set equal. We then define, for $x\in\mathbb R^c$,
\begin{equation}\label{def:FinalFormulaf}\begin{split}
    f_c^{(q)}(x) := &\sum_{\substack{(\mathcal A,\mathcal B,\mathcal C)\in\Pi^*_n\\ |\mathcal C|=c}}\ \sum_{\substack{\bunderline F_{\mathcal A}\in\Pi(\mathcal A)\\ \bunderline F_{\mathcal B}\in\Pi(\mathcal B)}} \mu(\bunderline F_{\mathcal A})\,\mu(\bunderline F_{\mathcal B}) \\
    &\qquad \times \int_{\mathbb R^{\nu(\bunderline F_{\mathcal A})+\nu(\bunderline F_{\mathcal B})}} \bigconv_{A\in\bunderline F_{\mathcal A}}\Lambda_{y_A}(a)\bigconv_{B\in\bunderline F_{\mathcal B}}\Lambda_{-y_B}(b) f\big(z(y,x)\big)\,q^{(z(y,x))}\,dy.
\end{split}\end{equation}
In the above formula, the coordinates of $x$ are labeled by the elements of $\mathcal C$ in increasing order. 
For $c=0$, the integrand is invariant under $y\mapsto y+(t,\dots,t)$, and the integral is taken over the hyperplane $\{y_{A_1}=0\}$ for a fixed block $A_1\in\bunderline F_{\mathcal A}$ (or $\{y_{B_1}=0\}$ if $\mathcal A=\emptyset$).

Finally, let
\begin{equation}\label{eq:Wc} 
    W_c(x):=\det\big[K(x_i-x_j)\big]_{i,j=1}^{c} \qquad\text{with}\qquad K(x)=\frac{\sin\pi x}{\pi x} 
\end{equation}
be the sine-kernel determinant, with $W_0(x):=1$.

We are now ready to state the main result of the paper, which gives an asymptotic formula for the twisted
$n$-level correlations, provided that the Fourier transform of the test function $f$ has suitably restricted support. These results do not depend on the recently proposed resolutions of RH \cite{AlpogeClaude2026,OpenAI2026ERH}.

\begin{thm}\label{MainTheorem}
    Fix $\delta>0$, let $q\geq1$ and $\phi$ satisfy Hypothesis~\ref{K-supportCondition}.
    \begin{itemize}
    \item[(i)] If $q=\frac{a}{b} \in \mathbb{Q}$ with $(a,b)=1$, $ab\ll T^{\sigma}$, and $\omega(a)+\omega(b)\leq n$, then
    \begin{equation*}
        R_n^{(q)}(f,T) = \frac{N(T) k(\mathbf{h})}{\sqrt{ab}} \sum_{c=0}^n \int_{\mathbb{R}^c} f_c^{(q)}(x) W_c(x) \, \delta\Big(\frac{x_1+\dots +x_c}{c} \Big) dx + O \bigg( \frac{T}{\sqrt{ab}} \prod_{p \, | \, ab } \frac{\log p}{\log T} \bigg),
    \end{equation*}
    where, for $c=0$, the $\delta$-function is interpreted as $1$.
    \item[(ii)] If $q=\frac{a}{b}\in\mathbb Q$ with $(a,b)=1$, $ab\ll T^{\sigma}$, and
    $\omega(a)+\omega(b)>n$, then
    \begin{equation*}
        R_n^{(q)}(f,T) \ll \frac{T^{1-\delta/4}}{\sqrt{ab}}.
    \end{equation*}
    \item[(iii)] Finally, if $q\in\mathbb R\setminus\mathbb Q$, then   
    \begin{equation*}
        R_n^{(q)}(f,T) \ll \frac{T^{1-\delta/8}}{\sqrt{q}}.
    \end{equation*}
    \end{itemize}
    The implied constants depend only on $n$, $\delta$, $\phi$ and $\mathbf h$; in particular, $q$ may depend on $T$.
\end{thm}

As we outline in Section~\ref{Section:SketchoftheProof}, the main term in (i) is roughly of size $\frac{T\log T}{\sqrt{ab}}\prod_{p\mid ab}\frac{\log p}{\log T}$, so the error term is smaller by a factor $\log T$ compared to the main term.

\subsection{Special cases of Theorem~\ref{MainTheorem}}
For $q=1$, only $(\mathcal A,\mathcal B,\mathcal C)=(\emptyset,\emptyset,\{1,\dots,n\})$ contributes to the main term of $R_n^{(q)}(f,T)$ in Theorem~\ref{MainTheorem}, and $f^{(1)}_n=f$; thus part (i) recovers the theorem of Rudnick--Sarnak \cite{RS1} for smooth weights. 

In the case $n=1$ and $q=p^k$ a prime power, only $c=0$ contributes, for which we have $f_0^{(q)}=-\frac{\Lambda(q)}{\log T}\phi(0)$. 
Hence, part (i) of Theorem~\ref{MainTheorem} reduces to a smoothed form of the formula of Landau \cite{Landau} and Gonek \cite{Gonek1,Gonek84},
$$ R_1^{(q)}(f,T) = -\frac{T}{2\pi}\,\frac{\Lambda(q)}{\sqrt q}\,k(\mathbf h)\,\phi(0)+O\Big(\frac{T}{\sqrt q}\,\frac{\log p}{\log T}\Big). $$

When $n=2$ and $q=p^k$ is a prime power, Theorem~\ref{MainTheorem} gives an asymptotic formula for the twisted pair correlation considered in~\cite[Proposition~1.7]{FaG1}, with smooth weights and without relying on RH. 
Note that~\cite{FaG1} provides a pointwise asymptotic formula for the twisted pair correlation
function, whereas Theorem~\ref{MainTheorem} recovers an integrated form of it.
We provide a detailed comparison in Section~\ref{subsec:OldvsNew}.

The structure of the main term in Theorem~\ref{MainTheorem} simplifies considerably if the twist
does not grow too fast as $T\to\infty$. More precisely, in the range $ab=T^{o(1)}$, the oscillating
factors in the definition of $f_c^{(q)}$ become negligible, and the main term depends on $q$ only through
the factor $\frac{1}{\sqrt{ab}}\prod_{p\mid ab}\frac{\log p}{\log T}$ and through the number of distinct prime factors of $ab$. This is made precise in the following corollary.

\begin{cor}\label{cor:Smallab}
    Let $q=\frac ab$ and $\phi$ be as in part (i) of Theorem~\ref{MainTheorem},
    with $r:=\omega(ab)$.
    Further assume that $\phi$ is symmetric under permutations of its arguments.
    Then
    \begin{equation*}
        R_n^{(q)}(f,T) = \frac{N(T)}{\sqrt{ab}} \prod_{p \, | \, ab} \frac{\log p}{\log T} \Big( k(\mathbf{h}) I_n^{(r)}(f) + O \Big( \frac{1+\log ab}{\log T} \Big) \Big),
    \end{equation*}
    with
    \begin{align*}
        I_n^{(r)}(f) := n! \sum_{c=0}^{n-r}& \frac{(-1)^{n-c}}{c!} \sum_{\substack{n_1 + \dots + n_r = n - c\\ n_i \ge 1}} \frac{1}{n_1 \cdots n_r} \\
        &\times \int_{\mathbb{R}^c} \int_{\mathbb{R}^r} f(y_1^{(n_1)},\dots, y_r^{(n_r)}, x) W_c(x) \delta\Big( \frac{x_1+\dots +x_c}{c} \Big) dy dx, 
    \end{align*}
    and $y^{(k)}$ denotes $y$ repeated $k$ times. For $c=0$, the integral over $x$ is omitted
    and the integral over $y$ is taken over the hyperplane $y_1=0$.
\end{cor}

When $ab$ is squarefree, part of these simplifications remains true in the full range of Theorem~\ref{MainTheorem}. 
Namely, each prime factor of $ab$ is absorbed by exactly one block, and the convolutions become sums over bijections between blocks and primes.
The case $q=p$ is particularly clean, and gives the natural $n$-level version of the Landau--Gonek formula for a prime twist.

\begin{cor}\label{cor:absquarefree}
    Let $q=p$ be a prime and $\phi$ be as in part (i) of Theorem~\ref{MainTheorem}.
    Further assume that $\phi$ is symmetric under permutations of its arguments. 
    Then
    \begin{equation*}\begin{split}
        R_n^{(p)}(f,T) = &\frac{N(T)k(\mathbf h)}{\sqrt p} \frac{\log p}{\log T}
        \sum_{c=0}^{n-1}(-1)^{n-c}\frac{n!}{c!\,(n-c)}\\
        & \times \int_{\mathbb R^c}\int_{\mathbb R} f\big(y^{(n-c)},x\big)\,e\Big(-\frac{cLy}{n}\Big)\,
        W_c(x)\,\delta\Big(\frac{x_1+\dots+x_c}{c}\Big)\,dy\,dx
        +O\Big(\frac{T\log p}{\sqrt p\,\log T}\Big),
    \end{split}\end{equation*}
    where the summand for $c=0$ is to be read as $(-1)^n(n-1)!\,f(0,\dots,0)$.
\end{cor}

\subsection{Applications}

We have two applications in mind, although it seems likely that there might be further ones.

The original motivation of this work was to generalize the results of \cite{FaG1} to higher correlations and thus to provide estimates for higher moments and cumulants of $\log \zeta$. The results here likely provide the tools to do so. More precisely, we believe that one can prove a version of the splitting conjecture for the cumulants of $\log \zeta$ assuming that Theorem \ref{MainTheorem} extends beyond the support conditions required in Hypothesis \ref{K-supportCondition}. Denoting by $\kappa_k(W)$ the $k$-th cumulant of a random variable $W$, this suggests a splitting of the form
\[ \kappa_k(\log |\zeta|) = \kappa_k(\log |P_X|) + \kappa_k(\log |Z_X|) + o(1), \]
where $P_X, Z_X$ are the corresponding prime and zero sums in the splitting conjecture \cite{GHK} and all functions are evaluated at a uniformly random point $\frac{1}{2} + i\tau$. The range of the parameter $X$ here could plausibly be taken as big as a power of $T$ depending on $k$, perhaps of size $T^{1/k}$. Moreover, one might be able to take the error term in a more quantitative form similar to the results in \cite{FaG1}.

This is related to work of Heap \cite{Heap}, who proved an order of magnitude result for the splitting conjecture assuming RH. On the level of cumulants, his result would likely correspond to an error term of size $O(1)$. In that sense, the conditional results here would be more precise, although relying on a stronger hypothesis.

A second potential application pertains to discrete correlations of zeta zeros. Namely to quantities of the shape
\begin{equation*}
    \sum_{\gamma \ne \gamma'} \zeta(\rho+\alpha) \overline{\zeta(\rho'+\beta)} w(\tilde \gamma - \tilde \gamma')  
\end{equation*}
or similar. The reason is that after an application of the approximate functional equation, one would obtain terms roughly of the shape
\begin{equation*} 
    \sum_{m, n \le \sqrt{T}} m^{-1/2-\alpha} n^{-1/2-\beta} \sum_{\gamma, \gamma'} m^{-i \gamma} n^{i \gamma'} w(\tilde \gamma - \tilde \gamma').  
\end{equation*}
The inner sum can then be transformed into a twisted pair correlation, to which one might be able to apply Theorem \ref{MainTheorem}. Many variants of this problem could be constructed in which the twisted correlation result may be applicable, although the support condition would presumably require extension in some of them.

\subsection{Sketch of the proof and structure of the main term of Theorem~\ref{MainTheorem}}\label{Section:SketchoftheProof}

We briefly describe where the main term in Theorem~\ref{MainTheorem} comes from. By M\"obius inversion, $R_n^{(q)}(f,T)$ reduces to sums over all $\nu$-tuples of zeros, with $\nu\leq n$ and no distinctness condition, called unrestricted correlations; we describe the case $\nu=n$, the others being identical.
To each of these sums, we apply the explicit formula, which expresses each sum over zeros
as two sums $S^+$ and $S^-$ over prime powers, plus a term containing Gamma factors;
see Lemma~\ref{ExplicitFormula}, noting that the polar terms can be ignored in view of Lemma~\ref{LemmaPolarTerms}.
After expanding the product, the resulting terms are indexed by
$\mathcal S=(\mathcal S_+,\mathcal S_-,\mathcal S_0)\in\Pi^*_n$:
an index $j\in\mathcal S_\pm$ carries a prime power $m_j$, weighted by $\Lambda(m_j)/\sqrt{m_j}$
and coming from $S^\pm$, while the indices in $\mathcal S_0$ carry the Gamma factors.
Accordingly, we set
$$ M:=\prod_{j\in\mathcal S_+}m_j \qquad\text{and}\qquad N:=\prod_{j\in\mathcal S_-}m_j. $$
Absorbing the twist into the test function produces the constraint
$\xi_1+\dots+\xi_n=-L$ (see~\eqref{30mar.3}),
which turns into a condition on $M$ and $N$:
a term contributes to the main term only if $\frac MN\approx q$;
more precisely, only if 
\begin{equation}\label{27nov.1}
    \Big| \log \frac{M}{qN} \Big| \ll T^{-1+\delta/3},
\end{equation}
as shown in Lemma~\ref{LemmaDraft.2}.
The contribution from outside this range is bounded in the proof of Lemma~\ref{Lemma3.1} for rational $q$ and in that of Proposition~\ref{Prop3.1++Irr} for irrational $q$.

For rational $q=\frac ab$, since $bM-aN$ is an integer, the bound~\eqref{27nov.1} together with~\eqref{K-supportConditionRat} forces the diagonal condition (Lemma~\ref{Lemma3.3})
\begin{equation}\label{27nov.2}
    bM=aN.
\end{equation}
For irrational $q$, near-diagonal terms satisfying~\eqref{27nov.1} may still occur even though $M=qN$ is impossible.
Condition~\eqref{K-supportConditionIrr2}, however, rules out those for which
$M/N$ in lowest terms has denominator at most $T^{\delta/6}$.
A spacing estimate for the remaining fractions then gives the desired power-saving bound for the unrestricted correlations (see Proposition~\ref{Prop3.1++Irr}), which in turn yields part~(iii) of Theorem~\ref{MainTheorem}.

Returning to the rational case $q=\frac{a}{b}$ with $(a,b)=1$, we note that the relation~\eqref{27nov.2} forces the divisibility conditions $a\mid M$ and $b\mid N$. Since $M$ is a product of $|\mathcal S_+|$ prime powers, it has at most $|\mathcal S_+|$ distinct prime factors, so that $\omega(a)\le|\mathcal S_+|$; similarly, $\omega(b)\le|\mathcal S_-|$. 
Therefore, diagonal terms exist only if $\omega(a)+\omega(b)\le n$; else, we obtain part (ii) of Theorem~\ref{MainTheorem} (see Corollary~\ref{CorOmega>n} together with M\"obius inversion). 
In other words, to realize the diagonal condition $bM=aN$, the twist absorbs at least one of the prime powers $m_j$ for each prime factor of $ab$. 

When $\omega(a)+\omega(b)\le n$, the prime powers attached to the indices in some subsets $\mathcal A\subseteq\mathcal S_+$ (resp. $\mathcal B\subseteq\mathcal S_-$) build $a$ (resp. $b$); cf.~\eqref{27nov.2}.
All other indices, which we collect in a set $\mathcal C$, behave as in the classical case of Rudnick and Sarnak: those in $\mathcal S_0$ carry the Gamma factors, while the remaining ones carry primes coprime to $ab$ that cancel in pairs between $M$ and $N$ (Proposition~\ref{LemmaD1}).
Summing over all partitions, the indices in $\mathcal C$ produce a sine-kernel determinant $W_c$ of dimension $c=|\mathcal C|$ (Proposition~\ref{prop:5.2}).
The prime powers attached to $\mathcal A\cup\mathcal B$ instead produce the arithmetic factors in $f_c^{(q)}$.
This explains the structure of the main term in part (i) of Theorem~\ref{MainTheorem}, expressed as a sum of lower-dimensional Rudnick--Sarnak main terms, one for each dimension $0\le c\le n-\omega(a)-\omega(b)$.

This also explains the size of the main term: each prime $p\mid ab$ costs a factor $\frac{\log p}{\log T}$ (see Lemma~\ref{LemmaConvolution}) and the relation $bM=aN$ produces the factor $\frac1{\sqrt{ab}}$. 
Accordingly, the main term in Theorem~\ref{MainTheorem} is roughly of size $\frac{T\log T}{\sqrt{ab}}\prod_{p\mid ab}\frac{\log p}{\log T}$, and the error term is smaller by a factor $\log T$.

\subsection{Structure of the paper}

In Section~\ref{Section:ExplicitFormula}, we introduce the unrestricted twisted $n$-level correlation $C_n^{(q)}(f,T)$ and expand it by using the explicit formula (see Lemma~\ref{ExplicitFormula}).
Section~\ref{Section:Diagonal} shows that, for a rational twist $q=\frac ab$, only the diagonal terms contribute to the main term, whereas there is no main term for irrational $q$ satisfying \eqref{K-supportConditionIrr2}.
The diagonal contribution is further refined and simplified in Sections~\ref{Section:RefiningDiagonal} and~\ref{Section:MainTerm}, leading to an asymptotic formula for $C_n^{(q)}(f,T)$.
The transition from $C_n^{(q)}(f,T)$ to $R_n^{(q)}(f,T)$ by M\"obius inversion is carried out in Section~\ref{Section:Distinct}, where we also prove Theorem~\ref{MainTheorem}.
Finally, in Section~\ref{Section:SpecialCases}, we compare our result with~\cite{FaG1} and prove
Corollaries~\ref{cor:Smallab} and~\ref{cor:absquarefree}.

\subsection*{Acknowledgments and AI statement} 
All results in this work are due to the authors. Opus 5.5 was used for proof-reading and to create the Lean 4 formalisation, which is available under
\url{https://github.com/MaximGerspach/TwistedZetaCorrelations}. In the process, this gave a simplified formulation of Corollaries \ref{cor:Smallab} and \ref{cor:absquarefree} and a simplified Hypothesis \ref{K-supportCondition} in the case $q \not \in \mathbb{Q}$.

\section{Unrestricted twisted \texorpdfstring{$n$}{n}-correlations and explicit formula} \label{Section:ExplicitFormula}

Let $n\in\mathbb N$, $q\geq 1$, $\phi \in C_c^{\infty}(\mathbb R^n)$, and let $f$ be given by~\eqref{30mar.1}. Let also $h_j(r)= \int_{\mathbb R} g_j(x) e^{irx} dx$ with $g_j\in C^{\infty}_{c}(\mathbb R)$. 
Since the explicit formula involves sums over all $n$-tuples of zeros, we introduce the unrestricted twisted $n$-level correlation of the zeros: 
\begin{equation*}
    C_n^{(q)}(f,T) := \sum_{\gamma_1, \dots, \gamma_n} h_1 \left( \frac{\gamma_1}{T} \right) \cdots h_n \left( \frac{\gamma_n}{T} \right)  q^{i \frac{ \gamma_1 + \dots + \gamma_n}{n}} f \left( \frac{\log T}{2 \pi} \gamma_1,\dots, \frac{\log T}{2 \pi} \gamma_n \right).
\end{equation*}
The sum runs over all $n$-tuples of nontrivial zeros $\rho_j=\frac12+i\gamma_j$ of $\zeta$, counted with multiplicity, and we suppress the dependence on $\mathbf h=(h_1,\dots,h_n)$. 
This is the analog of $R_n^{(q)}(f,T)$ without the condition that the zeros are distinct; $R_n^{(q)}(f,T)$ is recovered from such sums by M\"obius inversion; see Section~\ref{Section:Distinct}. 
Note that, without assuming RH, the $\gamma_j$ may be complex; the summand still makes sense, since $h_j$ and $f$ are entire. 

Using~\eqref{30mar.1}, we may rewrite $C_n^{(q)}(f,T)$ as
\begin{align}\label{30mar.3}
    C_n^{(q)}(f,T) = \int_{\mathbb R^n} \phi^{(q)}\left( \xi\right) \delta(\xi_1+\dots +\xi_n+L)
    \prod_{j=1}^{n} \bigg(\sum_{\gamma_j} h_j \left( \frac{\gamma_j}{T} \right) T^{-i\gamma_j \xi_j} \bigg) d\xi,
\end{align}
where the shifted function $\phi^{(q)}$ is as in~\eqref{25nov.2}.

A key tool is the explicit formula, in the following form; see Rudnick--Sarnak \cite{RS1}, Proposition 2.1 and Equation (3.13). 

\begin{lem}[Explicit formula]\label{ExplicitFormula}
    Let $g\in C_c^{\infty}(\mathbb R)$ and $h(r)=\int_{\mathbb R} g(u) e^{i r u} du $. Then, denoting by $\rho=\frac12 + i\gamma$ the nontrivial zeros of $\zeta$ (with multiplicity, without assuming RH), we have
    \begin{align*}
        \sum_{\gamma} h\left(\frac{\gamma}{T}\right) T^{-i\gamma \xi} 
        = Tg_T(\xi T\log T) + TS^+(\xi) + TS^-(\xi) + P(\xi)
    \end{align*}
    where
    \begin{align*}
        P(\xi) &:= h\left(-\frac{i}{2T}\right) T^{-\xi/2} + h\left(\frac{i}{2T}\right)T^{\xi/2} \\
        g_T(x) &:= \frac{1}{2\pi} \int_{\mathbb R} h(r) \left( \frac{\Gamma_{\mathbb R}'}{\Gamma_{\mathbb R}}(\tfrac{1}{2}+iTr) + \frac{\Gamma_{\mathbb R}'}{\Gamma_{\mathbb R}}(\tfrac{1}{2}-iTr)\right) e^{-irx} dr \\ 
        S^\pm(\xi) &:= -\sum_{m=1}^{\infty} \frac{\Lambda(m)}{\sqrt{m}} g(\xi T\log T \pm T\log m), 
    \end{align*}
    and $\Gamma_{\mathbb R}(s)=\pi^{-s/2}\Gamma(s/2)$.
\end{lem}

We now apply the explicit formula to each factor of the product over $j$ in \eqref{30mar.3}; the $j$-th factor then becomes $Tg_{j,T}(\xi_jT\log T)+TS_j^+(\xi_j)+TS_j^-(\xi_j)+P_j(\xi_j)$. 
Expanding the product over $j$, each term corresponds to a decomposition $\{1,\dots,n\}=\mathcal P\cup\mathcal S_+\cup\mathcal S_-\cup\mathcal S_0$
into (disjoint, possibly empty) parts, where $j$ belongs to $\mathcal P$, $\mathcal S_+$, $\mathcal S_-$ or $\mathcal S_0$
according to whether the $j$-th factor is replaced by $P_j$, $TS_j^+$, $TS_j^-$ or $Tg_{j,T}$.
Our first goal is to discard the terms containing at least one polar term, that is, those with $\mathcal P\neq\emptyset$.

\begin{lem}\label{LemmaPolarTerms}
    Fix $\delta>0$, let $q\geq 1$ and $\phi$ satisfy Hypothesis~\ref{K-supportCondition}.
    Then
    \begin{align*}
        C_n^{(q)}(f,T) = T^n &\int_{\mathbb R^n} \phi^{(q)}\left( \xi \right) \delta \Big(\sum_j \xi_j + L \Big) \\
        & \times \prod_{j=1}^{n} \left( g_{j,T}(\xi_j T\log T) + S_j^+(\xi_j) + S_j^-(\xi_j) \right) d\xi + O \left( T^{\sigma/2} \right).
    \end{align*}
\end{lem}

\begin{proof}
    Applying Lemma~\ref{ExplicitFormula} to each factor in \eqref{30mar.3} and expanding the product, it
    suffices to show that each term with $\mathcal P\neq\emptyset$ is $O(T^{\sigma/2})$; without loss of generality, we may
    assume $1\in\mathcal P$. 
    We have
    \[ P_1(\xi_1) \ll T^{|\xi_1|/2}. \]
    By the support condition on $\phi^{(q)}$, for any $\xi$ that contributes to \eqref{30mar.3} we have
    \begin{align*} 
    |\xi_1| \le \sigma - \sum_{j=2}^n |\xi_j|
    \end{align*}
    and therefore
    \begin{equation*}
        T^{|\xi_1|/2} \ll T^{\sigma/2} \prod_{j=2}^n T^{-|\xi_j|/2}.
    \end{equation*}
    Plugging this into \eqref{30mar.3} to bound the contribution from a polar term $P_1(\xi_1)$ gives a bound of 
    \begin{align*}
        \ll T^{\sigma/2} \int_{\mathbb{R}^n} & |\phi^{(q)}(\xi)|\delta(\xi_1+\dots +\xi_n+L) \prod_{\substack{j \in \mathcal{P} \\ j \ne 1}} \big(T^{-|\xi_j|/2} |P_j(\xi_j)| \big)  \\
        & \times \prod_{j \in \mathcal{S}_+ } \big (T^{1-|\xi_j|/2} |S_j^+(\xi_j)|\big ) \prod_{j \in \mathcal{S}_- } \big(T^{1-|\xi_j|/2} |S_j^-(\xi_j)| \big) \prod_{j \in \mathcal{S}_0 } \big(T^{1-|\xi_j|/2} |g_{j,T}(\xi_j T \log T)| \big) d\xi.
    \end{align*}
    Next, we can integrate with respect to $\xi_1$. Crudely bounding
    \[ \phi^{(q)}\left( \xi \right) \ll \mathbf{1}(|\xi_j| \le \sigma \, \forall \, j), \]
    this allows us to separate the remaining variables and arrive at a bound of the shape
    \begin{align*} 
        \ll T^{\sigma/2} &\bigg( \prod_{\substack{j \in \mathcal{P} \\ j \ne 1}} \int_{|\xi_j| \le \sigma} T^{-|\xi_j|/2} |P_j(\xi_j)| d\xi_j \bigg) \bigg( \prod_{j \in \mathcal{S}_+} \int_{|\xi_j| \le \sigma} T^{1-|\xi_j|/2} |S_j^+(\xi_j)| d\xi_j \bigg) \\
        & \times \bigg( \prod_{j \in \mathcal{S}_-} \int_{|\xi_j| \le \sigma} T^{1-|\xi_j|/2} |S_j^-(\xi_j)| d\xi_j \bigg) 
        \bigg( \prod_{j \in \mathcal{S}_0} \int_{|\xi_j| \le \sigma} T^{1-|\xi_j|/2} |g_{j,T}(\xi_j T \log T)| d\xi_j \bigg).
    \end{align*}
    Hence, it now suffices to show that each of these integrals is bounded.
    For the polar terms this is immediate since $P_j(\xi_j) \ll T^{|\xi_j|/2}$ for all $j$. For the $\Gamma$ factor terms involving $g_{j,T}$, it is an immediate consequence of \cite[Lemma 3.1 (2)]{RS1}. We will thus restrict our attention to $j \in \mathcal{S}_+$, noting that $j \in \mathcal{S}_-$ can be bounded in the same way. Expanding the definition of $S^+$, by the compact support condition on $g_j$, we may assume that
    \[ \xi_j = - \frac{\log m_j}{\log T} + O\left(\frac{1}{T \log T}\right) \]
    and (equivalently)
    \[ m_j = T^{-\xi_j}(1+O(T^{-1})). \]
    In particular, we may restrict to $\xi_j \le 0$. Exchanging the sum and the integral and then integrating, we deduce that
    \begin{align*}
        \int_{|\xi| \le \sigma} T^{1-|\xi|/2} |S_j^+(\xi)| d\xi 
        \ll \frac{1}{\log T} \sum_{m \le 2 T^\sigma} \frac{\Lambda(m)}{m} \ll 1.
    \end{align*}
    The claim follows.
\end{proof}

By Lemma~\ref{LemmaPolarTerms}, and expanding the remaining product over $j$, we therefore obtain
\begin{align*}
    C_{n}^{(q)}(f,T) 
    = \sum_{\substack{\mathcal S \in \Pi^*_n \\ \mathcal S = (\mathcal S_+,\mathcal S_-,\mathcal S_0)}} (-1)^{|\mathcal S_+|+|\mathcal S_-|} \sum_{\substack{ (m_i)_{i\in \mathcal S_+} \\ (m_j)_{j\in \mathcal S_-} }} \frac{\prod_{i\in \mathcal S_+}\Lambda(m_i) \prod_{j\in \mathcal S_-}\Lambda(m_j)}{\prod_{i\in \mathcal S_+} \sqrt{m_i} \prod_{j\in \mathcal S_-} \sqrt{m_j}} A_{\mathcal S}^{(q)}(m,T) 
    + O(T^{\sigma/2})
\end{align*}
where $\Pi^*_n$ is the set of partitions of $\{1,\dots,n\}$ into three labeled, possibly empty, parts and
\begin{equation}\begin{split}\label{30mar.5}
    A_{\mathcal S}^{(q)}(m,T) &= T^n \int_{\mathbb R^n} \prod_{i\in \mathcal S_+} g_i(\xi_i T\log T + T\log m_i)  \prod_{j\in \mathcal S_-} g_j(\xi_j T\log T - T\log m_j) \\
    & \hspace{2.5cm}  \times \prod_{\ell\in \mathcal S_0} g_{\ell,T}(\xi_\ell T\log T) \; \phi^{(q)}\left( \xi\right) \delta \left( \xi_1 + \cdots + \xi_n + L \right) d\xi.
\end{split}\end{equation}

\section{Unrestricted twisted \texorpdfstring{$n$}{n}-correlations: reduction to the diagonal case} \label{Section:Diagonal}

The main goal of this section, culminating in Propositions~\ref{Prop3.1++} and~\ref{Prop3.1++Irr}, is to show that, for rational $q=\frac{a}{b}$ with $(a,b)=1$, only the diagonal terms $$ b \prod_{i\in \mathcal S_+} m_i = a \prod_{j\in \mathcal S_-} m_j $$
contribute to the main term of $C^{(q)}_n(f,T)$, while for irrational $q$ satisfying~\eqref{K-supportConditionIrr2} there is no main term. 
We begin by showing that the support condition on $\phi^{(q)}$ imposes upper bounds on the variables of summation $m$ in $A_{\mathcal S}^{(q)}(m,T)$, defined in \eqref{30mar.5}.

Throughout,
\begin{equation}\label{4sept.0} 
M:=\prod_{i\in \mathcal S_+} m_i,\qquad 
N:=\prod_{j\in \mathcal S_-} m_j, \qquad
L:= \frac{\log q}{\log T}\geq 0.\end{equation}

\begin{lem}\label{Lemma3.2}\emph{[Analog of Rudnick--Sarnak, Lemma 3.2]}
    Fix $\delta>0$, let $q\geq 1$ and $\phi$ satisfy Hypothesis~\ref{K-supportCondition}. For $T$ sufficiently large, if $A^{(q)}_{\mathcal S}(m,T) \neq 0$, then 
    \begin{enumerate}
        \item[(i)]  $m_j\ll T^{(\sigma+L)/2}$ for all $j\in \mathcal S_+\cup \mathcal S_-$,
        \item[(ii)] $MN\ll T^{\sigma}$.
    \end{enumerate}
    If moreover $\tfrac{qN}{2}\le M\le2qN$, then also
    \begin{enumerate}
        \item[(iii)] $N\ll T^{(\sigma-L)/2}$, $M\ll T^{(\sigma+L)/2}$,
        \item[(iv)] $\sqrt{MN}\asymp\sqrt q\,N$.
    \end{enumerate}
\end{lem}

\begin{proof}
    As in the proof of Rudnick--Sarnak, the integrand in the definition of $A_{\mathcal S}^{(q)}(m,T)$ is zero unless $\xi$ satisfies
    $$ \begin{cases} 
        |\xi_1| + \dots + |\xi_n| \leq \sigma, \\
        \xi_1+\dots+\xi_n+L=0, \\
        |\xi_i\log T+\log m_i|\ll 1/T \text{ for } i\in \mathcal S_+,\\
        |\xi_j\log T-\log m_j|\ll 1/T \text{ for } j\in \mathcal S_-.
    \end{cases} $$
    The last two conditions above imply that, for every $j \in \mathcal S_+ \cup \mathcal S_-$, $|\xi_j|\log T$ equals $\log m_j$ up to an error of $O(1/T)$.
    Therefore, $m_j T^{-|\xi_j|} = 1+O(1/T)$, and then $m_j \ll T^{|\xi_j|}$.
    We obtain 
    $$|\xi_j | = \frac{1}{2} \Big( |\xi_j| + \big| \sum_{i \ne j} \xi_i + L \big| \Big) \leq \frac{\sigma+L}{2},$$
    by the support condition of $\phi^{(q)}$.
    Since $m_j \ll T^{|\xi_j|}$, this in turn implies (i). By multiplying over $j$, we also obtain (ii); indeed,
    $$ MN = \prod_{i\in \mathcal S_+} m_i \; \prod_{j\in \mathcal S_-} m_{j} 
    \ll T^{\sum_j |\xi_j|}
    \ll T^{\sigma}. $$

    Under the extra assumption $\tfrac{qN}{2}\le M\le2qN$, one immediately has $N^2 \ll MN/q \ll T^\sigma/q$ and therefore $M \ll qN \ll \sqrt{q} T^{\sigma/2}$, ending the proof of (iii). The last claim is obvious.
\end{proof}

We further define $\tilde A_{\mathcal S}^{(q)}(m,T)$ as in \eqref{30mar.5} with the region of integration in the variables with indices $j\in \mathcal S_0$ restricted to $|\xi_jT\log T| \ll T^{\delta/3}$. Analogously, we define $ \tilde C_n^{(q)}(f,T)$ by replacing $A_{\mathcal S}^{(q)}(m,T)$ with $\tilde A_{\mathcal S}^{(q)}(m,T)$ in the expansion of $C_n^{(q)}(f,T)$. As shown in the following lemma, this additional truncation forces a \lq\lq near-diagonal\rq\rq\ condition.

\begin{lem}\label{LemmaDraft.2}
    Fix $\delta>0$, let $q\geq 1$ and $\phi$ satisfy Hypothesis~\ref{K-supportCondition}. If $m_j\ll T^{(\sigma+L)/2}$ for all $j\in \mathcal S_+\cup \mathcal S_-$ and $MN\ll T^{\sigma}$, then 
    $$\tilde A^{(q)}_{\mathcal S}(m,T) = 0$$ 
    unless
    $$ \Big| \log \frac{M}{qN} \Big| \ll T^{-1+\delta/3}. $$
\end{lem}

\begin{proof}
    The integrand in the definition of $\tilde A_{\mathcal S}^{(q)}(m,T)$ is zero unless
    $$ \begin{cases}
        |\xi_1| + \dots + |\xi_n| \leq \sigma, \\
        \xi_1+\dots+\xi_n+L=0, \\
        |\xi_i\log T+\log m_i|\ll 1/T \, \quad \text{ for } i\in \mathcal S_+,\\
        |\xi_j\log T-\log m_j|\ll 1/T \quad \text{ for } j\in \mathcal S_-, \\
        |\xi_{\ell} \log T| \ll T^{-1+\delta/3} \quad\quad\quad\; \,\text{ for } \ell \in \mathcal S_0.
    \end{cases} $$
    In the notation of Equation~\eqref{4sept.0}, by Lemma~\ref{Lemma3.2}, we have $MN \ll T^{\sigma}.$ Moreover,
    \begin{align*}
        \left| \log\frac{M}{qN} \right| 
        &= \Big| \sum_{i\in \mathcal S_+} \log m_i - \sum_{j\in \mathcal S_-} \log m_j -\log q + \log T (\xi_1+\dots+\xi_n+L) \Big| \\
        &= \Big| \sum_{i\in\mathcal S_+} (\xi_i\log T+\log m_i) + \sum_{j\in\mathcal S_-} (\xi_j\log T-\log m_j)  + \sum_{j\in \mathcal S_0} \xi_j\log T \Big|.
    \end{align*}
    The claimed bound follows by applying the triangle inequality and the last three conditions above:
    \begin{align*}
        \left| \log\frac{M}{qN} \right| 
        &\leq  \sum_{i\in\mathcal S_+} |\xi_i\log T+\log m_i| + \sum_{j\in\mathcal S_-} |\xi_j\log T-\log m_j|  + \sum_{j\in \mathcal S_0} |\xi_j|\log T
        \ll T^{-1+\delta/3}.
    \end{align*}
\end{proof}

At this stage, the rationality of the twist plays an important role. 
If $q=a/b$ is rational, then under~\eqref{K-supportConditionRat}
the near-diagonal condition of Lemma~\ref{LemmaDraft.2} in fact forces
$aN=bM$, so only the genuinely diagonal terms survive in the
truncated sum. 
On the other hand, if $q$ is irrational, there are no diagonal terms, but near-diagonal ones may exist: condition~\eqref{K-supportConditionIrr2} excludes those for which $\frac MN$ has a small denominator; then we show that the remaining ones are too sparse to produce a main term.
We first treat the rational case, which culminates in Proposition~\ref{Prop3.1++}, and then the irrational case in Proposition~\ref{Prop3.1++Irr}.

\begin{lem}\label{Lemma3.3}\emph{[Analog of Rudnick--Sarnak, Lemma 3.3]}
    Fix $\delta>0$, let 
    $q = \frac{a}{b} \geq 1$ be rational, in lowest terms,
    and let $\phi$ satisfy Hypothesis~\ref{K-supportCondition}. 
    Let $(m_j)_{j\in \mathcal S_+ \cup \mathcal S_-}$ be prime powers with $m_j\ll T^{(\sigma+L)/2}$ and $MN\ll T^{\sigma}$. Then, for $T$ sufficiently large, we have
    $$\tilde A^{(q)}_{\mathcal S}(m,T) = 0 $$ 
    unless $aN=bM$.
\end{lem}

\begin{proof}
    Assume that $\tilde A^{(q)}_{\mathcal S}(m,T) \neq 0$. Then Lemma~\ref{LemmaDraft.2} gives $|\log\frac{bM}{aN}| \ll T^{-1+\delta/3}=o(1)$, which in turn implies $aN \asymp bM$. Hence, if $aN\neq bM$, being distinct positive integers, $|bM-aN|\geq 1$. This yields
    \begin{align*}
        T^{-1+\delta/3} 
        \gg \Big| \log \frac{bM}{aN} \Big| 
        &= \Big| \log\Big( 1+ \frac{bM-aN}{aN}\Big) \Big| 
        \gg \frac{|bM-aN|}{aN} \\
        &\gg \frac{1}{aN}
        \gg \frac{1}{\sqrt{abMN}} 
        \gg T^{-\frac{\sigma}{2}-\frac{1}{2}\frac{\log(ab)}{\log T}}
        \gg T^{-1+\delta/2} 
    \end{align*}
    by \eqref{K-supportConditionRat}.
    For $T$ sufficiently large, this is a contradiction; hence $aN=bM$.
\end{proof}

We now employ the following lemma from \cite{RS1} to upper bound the difference between $A_{\mathcal S}^{(q)}(m,T)$ and $\tilde A_{\mathcal S}^{(q)}(m,T)$.  

\begin{lem}\label{Lemma3.4}\emph{[Analog of Rudnick--Sarnak, Lemma 3.4]}
    Fix $\delta>0$, let $q\geq 1$ and $\phi$ satisfy Hypothesis~\ref{K-supportCondition}.
    Denote $M=\prod_{i\in\mathcal S_+}m_i$ and $N= \prod_{j\in\mathcal S_-}m_j$. If $MN \ll T^{\sigma}$, then
    $$A_{\mathcal S}^{(q)}(m,T) - \tilde A_{\mathcal S}^{(q)}(m,T) \ll \begin{cases} T^{1-\delta/3}(\log T)^{-|\mathcal S_+|-|\mathcal S_-|} & \text{if } |\log \frac{M}{qN}|\ll T^{-1+\delta/3} \\ (\log T)^{-|\mathcal S_+|-|\mathcal S_-|}/|\log \frac{M}{qN}| & \text{if } |\log \frac{M}{qN}|\gg T^{-1+\delta/3}. \end{cases}$$
\end{lem}

\begin{proof}
    The proof of \cite[Lemma 3.4]{RS1} applies verbatim. 
\end{proof}

Upon summing over the $m$-variables, we derive the following formula for $C_{n}^{(q)}(f,T)$. 

\begin{lem}\emph{[Analog of Rudnick--Sarnak, Proposition 3.1]}\label{Lemma3.1}
    Fix $\delta>0$, let 
    $q = \frac{a}{b} \geq 1$ be rational, in lowest terms, with $ab\ll T^\sigma$,
    and let $\phi$ satisfy Hypothesis~\ref{K-supportCondition}.
    Then
    $$C_n^{(q)}(f,T) = \tilde C_n^{(q)}(f,T) + O\bigg( \frac{T^{1-\delta/3}}{\sqrt{ab}}\log T\bigg).$$
\end{lem}

\begin{proof}
    As usual, denote $M= \prod_{i\in \mathcal S_+}m_i$ and $N= \prod_{j\in \mathcal S_-}m_j$. We write $ C_{n}^{(q)}(f,T)- \tilde  C_{n}^{(q)}(f,T)$ as $\sum_{\text{diag}} + \sum_{\text{off}}$ according to whether $|\log(M/qN)| \ll T^{-1+\delta/3}$ or not, i.e.,
    \begin{equation*} 
        C_{n}^{(q)}(f,T)- \tilde  C_{n}^{(q)}(f,T)
        \ll \max_{\mathcal S \in \Pi^*_n} \Big( \Sigma_{\text{diag}} + \Sigma_{\text{off}}\Big)
        + T^{\sigma/2}
    \end{equation*}
    where
    \begin{align*}
        \Sigma_{\text{diag}} 
        :&= \sum_{\substack{(m_i)_{i\in \mathcal S_+}, (m_j)_{j\in\mathcal S_-} \\ MN\ll T^{\sigma} \\ |\log(M/qN)|\ll T^{-1+\delta/3}}} \frac{\prod_{i\in \mathcal S_+}\Lambda(m_i) \prod_{j\in \mathcal S_-}\Lambda(m_j)}{\prod_{i\in \mathcal S_+} \sqrt{m_i} \prod_{j\in \mathcal S_-} \sqrt{m_j}} \bigg( |A_{\mathcal S}^{(q)}(m,T) - \tilde A_{\mathcal S }^{(q)}(m,T) |\bigg) \\
        \Sigma_{\text{off}} 
        :&= \sum_{\substack{(m_i)_{i\in \mathcal S_+}, (m_j)_{j\in\mathcal S_-} \\ MN\ll T^{\sigma} \\ |\log(M/qN)|\gg T^{-1+\delta/3}}} \frac{\prod_{i\in \mathcal S_+}\Lambda(m_i) \prod_{j\in \mathcal S_-}\Lambda(m_j)}{\prod_{i\in \mathcal S_+} \sqrt{m_i} \prod_{j\in \mathcal S_-} \sqrt{m_j}} \bigg( |A_{\mathcal S}^{(q)}(m,T) - \tilde A_{\mathcal S }^{(q)}(m,T) |\bigg),
    \end{align*}
    and $T^{\sigma/2}$ comes from the polar terms; see Lemma~\ref{LemmaPolarTerms}.
    
    We start by bounding $\Sigma_{\text{diag}}$. 
    By Lemma~\ref{Lemma3.4}, we have
    \begin{align*} 
        \Sigma_{\text{diag}} 
        &\ll \frac{T^{1-\delta/3}}{(\log T)^{|\mathcal S_+|+|\mathcal S_-|}} \sum_{\substack{(m_i)_{i\in \mathcal S_+}, (m_j)_{j\in\mathcal S_-} \\ MN\ll T^{\sigma}\\ |\log(bM/aN)|\ll T^{-1+\delta/3}}} \frac{\prod_{i\in \mathcal S_+}\Lambda(m_i) \prod_{j\in \mathcal S_-}\Lambda(m_j)}{\prod_{i\in \mathcal S_+} \sqrt{m_i} \prod_{j\in \mathcal S_-} \sqrt{m_j}}\\
        & \ll \frac{T^{1-\delta/3}}{(\log T)^{|\mathcal S_+|+|\mathcal S_-|}} \sum_{\substack{MN\ll T^\sigma \\ bM=aN}}  \frac{\Lambda^{*|\mathcal S_+|}(M)\Lambda^{*|\mathcal S_-|}(N)}{\sqrt{MN}}
        \ll T^{1-\delta/3} \sum_{\substack{MN\ll T^\sigma \\ bM=aN}}  \frac{1}{\sqrt{MN}},
    \end{align*}
    since $\Lambda^{*v}(k)\leq (\log k)^v$ (see the definition of $\Lambda^{*v}$ in~\eqref{11dec.1} below) and, as in the proof of Lemma~\ref{Lemma3.3}, the condition $|\log(M/qN)|\ll T^{-1+\delta/3}$ forces $bM=aN$. In the remaining sum, we have $a|M$ and $b|N$, and we can therefore write
    \begin{align*} 
        \Sigma_{\text{diag}} 
        & \ll \frac{T^{1-\delta/3}}{\sqrt{ab}} \sum_{\sqrt{ab}M'\ll T^{\sigma/2}}  \frac{1}{M'}
        \ll \frac{T^{1-\delta/3}}{\sqrt{ab}} \log T.
    \end{align*}
    This provides a satisfactory bound for $\Sigma_{\text{diag}}$.
    
    We now deal with $\Sigma_{\text{off}}$; we apply Lemma~\ref{Lemma3.4} and get
    \begin{align*} 
        \Sigma_{\text{off}} 
        & \ll \frac{1}{(\log T)^{|\mathcal S_+| + |\mathcal S_-|}} \sum_{\substack{(m_i)_{i\in \mathcal S_+}, (m_j)_{j\in\mathcal S_-} \\ MN\ll T^{\sigma}\\ |\log(M/qN)|\gg T^{-1+\delta/3}}} \frac{\prod_{i\in \mathcal S_+}\Lambda(m_i) \prod_{j\in \mathcal S_-}\Lambda(m_j)}{\prod_{i\in \mathcal S_+} \sqrt{m_i} \prod_{j\in \mathcal S_-} \sqrt{m_j}|\log(M/qN)|} \\
        & \ll \sum_{\substack{MN\ll T^{\sigma} \\ M\neq qN}}  \frac{1}{\sqrt{MN}|\log(M/qN)|}.
    \end{align*}
    Without loss of generality, we assume $M<qN$, and then $M \ll T^{(\sigma+L)/2}$; the case $M>qN$ is analogous, with the roles of $a$ and $b$ interchanged. We split in two ranges according to whether $2M\leq qN$ or $M<qN<2M$. Namely,
    $$ \Sigma_{\text{off}} \ll S_1+S_2 ,$$
    where 
    \begin{align*} 
        S_1  :&= \sum_{\substack{MN\ll T^{\sigma} \\ M<qN<2M }} \frac{1}{\sqrt{MN}\log(qN/M)} \\
        S_2  :&= \sum_{\substack{MN\ll T^{\sigma} \\ 2M \leq qN}} \frac{1}{\sqrt{MN}\log(qN/M)} 
        \ll \sum_{MN\ll T^{\sigma} } \frac{1}{\sqrt{MN}} 
        \ll T^{\sigma/2} \log T \ll \frac{T^{1-\delta/3}}{\sqrt{ab}} \log T.
    \end{align*}
    Setting $h=aN-bM$, we have
    \begin{align*} 
        S_1  &\ll \sum_{\substack{MN\ll T^{\sigma} \\ M<qN<2M }} \frac{\sqrt{M}}{\sqrt{N}(qN-M)} 
        \\ &\ll \sqrt{ab}
        \sum_{0 < h \ll T} \frac{1}{h} \; \symbol{35}\big\{ (M,N) : aN-bM=h 
        \text{ with } M\ll T^{(\sigma+L)/2}\big\} 
        \ll T^{\sigma/2}  \log T.
    \end{align*}
    The last bound follows from the elementary fact that the number of solutions $(M,N)$ of the Diophantine equation $aN-bM=h$ with the constraint $M\ll T^{(\sigma+L)/2}$ is certainly bounded by $\ll T^{(\sigma+L)/2}/a = T^{\sigma/2}/\sqrt{ab}$, for $ab \ll T^{\sigma}$.
    This concludes the proof, by noting that $T^{\sigma/2} \ll T^{1-\delta/3}/\sqrt{ab}$.
\end{proof}

\begin{cor}\label{CorOmega>n}
        Fix $\delta>0$ and let $\phi$ satisfy Hypothesis~\ref{K-supportCondition}. Let $q=\frac{a}{b}\in\mathbb Q$ with $(a,b)=1$ and $ab\ll T^{\sigma}$. If $\omega(a)+\omega(b)>n$, then
        $$ C_n^{(q)}(f,T)\ll \frac{T^{1-\delta/3}}{\sqrt{ab}}\log T. $$
\end{cor}

\begin{proof}
    By Lemma~\ref{Lemma3.1}, it suffices to show that $\tilde C_n^{(q)}(f,T)=0$. 
    Lemma~\ref{Lemma3.3} ensures that only tuples such that $aN=bM$ contribute to $\tilde C_n^{(q)}(f,T)$. Since $(a,b)=1$, this condition forces $a\mid M$ and $b\mid N$. But $M$ (resp. $N$) is a product of $|\mathcal S_+|$ (resp. $|\mathcal S_-|$) prime powers, and then $\omega(a) + \omega(b)\leq |\mathcal S_+|+|\mathcal S_-|\leq n$, which gives a contradiction.
\end{proof}

We now complete the reduction to the diagonal in the rational case.

\begin{prop}\label{Prop3.1++}
    Fix $\delta>0$, let $q=\frac{a}{b} \in \mathbb Q$ with $(a,b)=1$ and $ab \ll T^{\sigma}$, and let $\phi$ satisfy Hypothesis~\ref{K-supportCondition}.
    Then, we have
    \begin{align*}
        C_n^{(q)}(f,T) &= N(T)  \sum_{\substack{\mathcal S \in \Pi^*_n \\ \mathcal S=(\mathcal S_+,\mathcal S_-,\mathcal S_0)}} D(T; \mathcal S,\phi) \bigg( k(\mathbf{h}) + O\bigg(\frac{1}{\log T}\bigg) \bigg) + O\bigg(\frac{T^{1-\delta/4}}{\sqrt{ab}} \bigg),
    \end{align*}
    where 
    $$ D(T; \mathcal S,\phi) := \bigg(\frac{-1}{\log T}\bigg)^{|\mathcal S_+|+|\mathcal S_-|} \sum_{\substack{ (m_i)_{i\in \mathcal S_+}\\ (m_j)_{j\in \mathcal S_-} }} \frac{\prod_{i\in \mathcal S_+}\Lambda(m_i) \prod_{j\in \mathcal S_-}\Lambda(m_j)}{\prod_{i\in \mathcal S_+} \sqrt{m_i} \prod_{j\in \mathcal S_-} \sqrt{m_j}} \phi^{(q)}\left( X_{\mathcal S}(m)\right) $$
    with the sum above being restricted to tuples $(m_j)_{j\in\mathcal S_+\cup \mathcal S_-}$ satisfying
    \begin{align}\label{1apr.4} \begin{cases}
        m_j\ll T^{(\sigma+L)/2} \quad \forall j\in \mathcal S_+\cup \mathcal S_- \\
        \prod_{i\in \mathcal S_+} m_i \; \prod_{j\in \mathcal S_-} m_{j} \ll T^{\sigma} \\
        b \prod_{i\in \mathcal S_+} m_i = a \prod_{j\in \mathcal S_-} m_{j}, \end{cases}
    \end{align}
    and 
    \begin{align}\label{2apr.5} 
        X_{\mathcal S}(m) = (X_1,\dots,X_n),
        \quad 
        X_i =  \begin{cases}
        - \frac{\log m_i}{\log T} & \text{if } i\in \mathcal S_+\\
        \frac{\log m_i}{\log T} & \text{if } i\in \mathcal S_-\\
        0 & \text{if } i\in \mathcal S_0.
    \end{cases}
    \end{align}
\end{prop}

\begin{proof}
    In light of Lemma~\ref{Lemma3.1}, we have 
    \begin{align}\label{1apr.2}
        C_n^{(q)}(f,T) = \sum_{\substack{\mathcal S \in \Pi^*_n \\ \mathcal S=(\mathcal S_+,\mathcal S_-,\mathcal S_0)}} (-1)^{|\mathcal S_+|+|\mathcal S_-|} \!\! \sum_{\substack{ (m_i)_{i\in \mathcal S_+}\\ (m_j)_{j\in \mathcal S_-} }} \frac{\prod_{i\in \mathcal S_+}\Lambda(m_i) \prod_{j\in \mathcal S_-}\Lambda(m_j)}{\prod_{i\in \mathcal S_+} \sqrt{m_i} \prod_{j\in \mathcal S_-} \sqrt{m_j}} \tilde A_{\mathcal S}^{(q)}(m,T)  + O\bigg(\frac{T^{1-\delta/4}}{\sqrt{ab}} \bigg)
    \end{align}
    where the inner sum is over the tuples satisfying \eqref{1apr.4}. Next, we apply the change of variables
    $$ y_i = \begin{cases}
        \xi_i T\log T + T\log m_i & \text{if } i\in \mathcal S_+,\\
        \xi_i T\log T - T\log m_i & \text{if } i\in \mathcal S_-,\\
        \xi_i T\log T & \text{if } i\in \mathcal S_0.
    \end{cases}$$
    in the integral defining $\tilde A_{\mathcal S}^{(q)}(m,T)$. Together with the constraints arising from Lemma~\ref{Lemma3.2} and Lemma~\ref{Lemma3.3}, we obtain 
    \begin{align}\label{1apr.3}
        \tilde A_{\mathcal S}^{(q)}(m,T) &= \frac{ T}{(\log T)^{n-1}} \int_{V} \prod_{i\in \mathcal S_+ \cup \mathcal S_-} g_i(y_i) \; \prod_{\ell\in \mathcal S_0 } g_{\ell,T}(y_\ell) \; \phi^{(q)}\left( X_{\mathcal S}(m,y)\right) dy,
    \end{align}
    with
    $$ V := \Big\{y\in\mathbb R^n : \quad|y_i|\ll 1 \text{ for } i\in\mathcal S_+\cup \mathcal S_-, \quad |y_\ell|\ll T^{\delta/3} \text{ for } \ell\in \mathcal S_0, \quad \sum_{i=1}^n y_i = 0 \Big\},$$
    and $X_{\mathcal S}(m,y) = (X_1,\dots , X_n)$ as well as
    $$ X_i =  \begin{cases}
        \frac{y_i}{T\log T} - \frac{\log m_i}{\log T} & \text{if } i\in \mathcal S_+\\
        \frac{y_i}{T\log T} + \frac{\log m_i}{\log T} & \text{if } i\in \mathcal S_-\\
        \frac{y_i}{T\log T} & \text{if } i\in \mathcal S_0.
    \end{cases}$$
    Next, recalling that $\phi\in C^1(\mathbb R^n)$ and using that on $V$ we have $|y|\ll T^{\delta/3}$, we Taylor expand $\phi^{(q)}(X_{\mathcal S}(m,y))$ around the point $y=0$. With this, Equation \eqref{1apr.3} reads
    \begin{align*}
            \tilde A_{\mathcal S}^{(q)}(m,T) &= \frac{ T}{(\log T)^{n-1}} \bigg( \phi^{(q)}\left( X_{\mathcal S}(m,0)\right) + O\bigg(\frac{T^{\delta/3}}{T\log T}\bigg) \bigg) \int_{V} \prod_{i\in \mathcal S_+ \cup \mathcal S_-} g_i(y_i) \; \prod_{\ell\in \mathcal S_0 } g_{\ell,T}(y_\ell)  dy\\
            &= \frac{N(T)}{(\log T)^{|\mathcal S_+|+|\mathcal S_-|}} \phi^{(q)}\left( X_{\mathcal S}(m,0)\right) \bigg( k(\mathbf{h}) + O\bigg(\frac{1}{\log T}\bigg) \bigg),
    \end{align*}
    where we employed \cite[Lemma 3.6]{RS1} to evaluate the remaining integral on the region $V$.
    Here, the term $O(1/\log T)$ comes from \cite[Lemma 3.6]{RS1} and does not depend on $m$. The error term from Taylor expansion is bounded pointwise on $V$, and then integrated against $\prod|g_i|\prod|g_{\ell,T}|$, which is $\ll(\log T)^{|\mathcal S_0|}$ by \cite[Lemma 3.1]{RS1}, exactly as in \cite[(3.43)]{RS1}. 
    It is smaller than $N(T)(\log T)^{-|\mathcal S_+|-|\mathcal S_-|}$ by a factor $T^{\delta/3-1}$, so, summing over the tuples as for $\Sigma_{\mathrm{diag}}$ in the proof of Lemma~\ref{Lemma3.1}, it is absorbed in the error term.
    Plugging this into \eqref{1apr.2}, we conclude the proof.
\end{proof}

To conclude this section, we show that the unrestricted twisted correlation $C_n^{(q)}(f,T)$ satisfies a power-saving bound for irrational twists
satisfying the Diophantine condition~\eqref{K-supportConditionIrr2}.

\begin{prop}\label{Prop3.1++Irr}
    Fix $\delta>0$, let $q \geq 1$ be irrational and $\phi$ satisfy Hypothesis~\ref{K-supportCondition}.
    Then
    \begin{align*}
        C_n^{(q)}(f,T) \ll \frac{T^{1-\delta/6}(\log T)^2}{\sqrt{q}}.
    \end{align*}
\end{prop}

\begin{proof}
We follow the same strategy as in the proof of Lemma \ref{Lemma3.1} with minor deviations. We split into a near-diagonal and an off-diagonal contribution according to whether $|\log \frac{M}{qN}|\ll T^{-1+\delta/3}$ as follows. By Lemma \ref{LemmaPolarTerms}, we have
\[ C_n^{(q)}(f,T) = \Sigma_{\textrm{near}} + \Sigma_{\textrm{far}} + O(T^{\sigma/2}), \]
where 
\begin{align*}
        \Sigma_{\text{near}} 
        :&= \sum_{\substack{\mathcal S \in \Pi^*_n \\ \mathcal S = (\mathcal S_+,\mathcal S_-,\mathcal S_0)}} (-1)^{|\mathcal S_+|+|\mathcal S_-|} \sum_{\substack{(m_i)_{i\in \mathcal S_+}, (m_j)_{j\in\mathcal S_-} \\ MN\ll T^{\sigma} \\ |\log(M/qN)|\ll T^{-1+\delta/3}}} \frac{\prod_{i\in \mathcal S_+}\Lambda(m_i) \prod_{j\in \mathcal S_-}\Lambda(m_j)}{\prod_{i\in \mathcal S_+} \sqrt{m_i} \prod_{j\in \mathcal S_-} \sqrt{m_j}} A_{\mathcal S}^{(q)}(m,T) \\
        \Sigma_{\text{far}} 
        :&= \sum_{\substack{\mathcal S \in \Pi^*_n \\ \mathcal S = (\mathcal S_+,\mathcal S_-,\mathcal S_0)}} (-1)^{|\mathcal S_+|+|\mathcal S_-|} \sum_{\substack{(m_i)_{i\in \mathcal S_+}, (m_j)_{j\in\mathcal S_-} \\ MN\ll T^{\sigma} \\ |\log(M/qN)|\gg T^{-1+\delta/3}}} \frac{\prod_{i\in \mathcal S_+}\Lambda(m_i) \prod_{j\in \mathcal S_-}\Lambda(m_j)}{\prod_{i\in \mathcal S_+} \sqrt{m_i} \prod_{j\in \mathcal S_-} \sqrt{m_j}} A_{\mathcal S}^{(q)}(m,T).
    \end{align*}

As before, in each of these terms, we consider only the choice of $\mathcal{S}$ that gives the largest contribution since the number of possible $\mathcal{S}$ is bounded.

We first deal with $\Sigma_{\text{far}}$. For the tuples in this sum, we have $\tilde A_{\mathcal S}^{(q)}(m,T)=0$ by Lemma~\ref{LemmaDraft.2}, so Lemma~\ref{Lemma3.4} bounds $A_{\mathcal S}^{(q)}(m,T)$ itself. Grouping the tuples by $M$ and $N$
and using $\Lambda^{*v}(k)\leq(\log k)^v$, with the convolution
notation of~\eqref{11dec.1} below, we obtain
    \begin{align*} 
        \Sigma_{\text{far}} 
        & \ll \frac{1}{(\log T)^{|\mathcal S_+| + |\mathcal S_-|}} \sum_{\substack{(m_i)_{i\in \mathcal S_+}, (m_j)_{j\in\mathcal S_-} \\ MN\ll T^{\sigma}\\ |\log(M/qN)|\gg T^{-1+\delta/3}}} \frac{\prod_{i\in \mathcal S_+}\Lambda(m_i) \prod_{j\in \mathcal S_-}\Lambda(m_j)}{\prod_{i\in \mathcal S_+} \sqrt{m_i} \prod_{j\in \mathcal S_-} \sqrt{m_j}|\log(M/qN)|}\\
        & \ll \sum_{\substack{MN\ll T^{\sigma}\\ |\log(M/qN)|\gg T^{-1+\delta/3}}} \frac{1}{\sqrt{MN} |\log(M/qN)|}
        \ll S_1 + S_2,
    \end{align*}
    with 
    \begin{align*} 
        S_1  :&= \sum_{\substack{MN\ll T^{\sigma}\\ T^{-1+\delta/3} \ll |\log(M/qN)|\leq \log 2}} \frac{1}{\sqrt{MN} |\log(M/qN)|}, \\
        S_2  :&= \sum_{\substack{MN\ll T^{\sigma}\\ |\log(M/qN)| \geq \log 2}} \frac{1}{\sqrt{MN} |\log(M/qN)|} 
        \ll \sum_{\substack{MN\ll T^{\sigma}}} \frac{1}{\sqrt{MN}} 
        \ll T^{\sigma/2} \log T 
        \ll \frac{T^{1-\delta/3}}{\sqrt{q}} \log T.
    \end{align*}
    To bound $S_1$, we do a dyadic decomposition according to the size of $|\log(M/qN)|$, and obtain 
    \begin{align*} 
        S_1  \ll  \sum_{\substack{T^{-1+\delta/3}\leq H \ll 1 \\ H \text{ dyadic}}} \frac{1}{H} \sum_{\substack{MN\ll T^{\sigma}\\ H \leq |\log(M/qN)| < 2H}} \frac{1}{\sqrt{MN}}
        \ll \sum_{\substack{T^{-1+\delta/3}\leq H \ll 1 \\ H \text{ dyadic}}} \frac{1}{H} \sum_{\substack{N\ll T^{\sigma/2}/\sqrt{q}}} \frac{qNH+1}{\sqrt{q}N}
    \end{align*}
    since for each given $N$ there are $\ll qNH+1 $ values of $M$ such that $H \leq |\log(M/qN)|<2H$. 
    This yields
    \begin{align*} 
        S_1  &\ll  \sqrt{q}\sum_{\substack{T^{-1+\delta/3}\leq H \ll 1 \\ H \text{ dyadic}}} \sum_{\substack{N\ll T^{\sigma/2}/\sqrt{q}}} 1
        + \frac{1}{\sqrt{q}} \sum_{\substack{T^{-1+\delta/3}\leq H \ll 1 \\ H \text{ dyadic}}} \frac{1}{H} \sum_{\substack{N\ll T^{\sigma/2}/\sqrt{q}}} \frac{1}{N} \\
        &\ll T^{\sigma/2}\log T
        + \frac{T^{1-\delta/3}}{\sqrt{q}}\log T
        \ll \frac{T^{1-\delta/3}}{\sqrt{q}}\log T.     
    \end{align*}

It thus remains to bound $\Sigma_{\text{near}}$. To this end, we begin by obtaining a trivial bound on $A_{\mathcal S}^{(q)}(m,T)$ along the lines of the proof of Lemma \ref{LemmaPolarTerms}. Assume first that $n \in \mathcal{S}_0$. Rewriting $\xi_n$ in \eqref{30mar.5} in terms of the other variables using the $\delta$ term, followed by bounding $\phi^{(q)} \ll 1$ and then separating the integration variables, we obtain
\begin{align*}
    A_{\mathcal S}^{(q)}(m,T) &\ll T^n \prod_{i\in \mathcal S_+} \Big( \int_{\mathbb{R}} |g_i(\xi_i T\log T + T\log m_i)| d\xi_i \Big) \prod_{j\in \mathcal S_-} \Big( \int_{\mathbb{R}} |g_j(\xi_j T\log T - T\log m_j)| d\xi_j \Big) \\
    & \hspace{7.8cm}  \times \prod_{\substack{\ell\in \mathcal S_0 \\ \ell \ne n}} \Big( \int_{\mathbb{R}} |g_{\ell,T}(\xi_\ell T\log T)| \; d\xi_\ell \Big) \Vert g_{n,T} \Vert_{\infty}.
\end{align*}
Substituting $y_i = \xi_i T \log T$ and using \cite[Lemma 3.1]{RS1}, this gives
\[ A_{\mathcal S}^{(q)}(m,T) \ll T (\log T)^{1-|\mathcal S_+|-|\mathcal S_-|}. \]
The case $n \in \mathcal S_+ \cup \mathcal S_-$ follows in the same way aside from gaining one factor of $\log T$ from the bound on $\Vert g_n \Vert_{\infty}$. Using $\Lambda^{*v}(k)\leq (\log k)^v$, this gives
\[ \Sigma_{\text{near}} \ll T \log T \sum_{\substack{MN\ll T^{\sigma} \\ |\log(M/qN)| \ll T^{-1+\delta/3} \\ \omega(MN) \le n}} \frac{1}{\sqrt{MN}}.  \]
Write $\frac{M}{N} = \frac{M'}{N'}$ for the fraction in lowest terms, so that
\[ \Sigma_{\text{near}} \ll T \log T \! \! \! \sum_{\substack{M'N'\ll T^{\sigma} \\ |\log(M'/qN')| \ll T^{-1+\delta/3} \\ (M',N') = 1 \\ \omega(M'N') \le n}} \frac{1}{\sqrt{M'N'}} \sum_{k \ll T^{(\sigma-L)/2}} \frac{1}{k} \ll \frac{T}{\sqrt{q}} (\log T)^2 \! \! \! \sum_{\substack{M'N'\ll T^{\sigma} \\ |\log(M'/qN')| \ll T^{-1+\delta/3} \\ (M',N') = 1 \\ \omega(M'N') \le n}} \frac{1}{N'}. \]
By \eqref{K-supportConditionIrr2}, we must have $N' > T^{\delta/6}$. We continue by splitting the sum according to the size of $N'$ into dyadic intervals. Our goal now is to show that there are very few fractions $\frac{M'}{N'}$ close to $q$ for any $N' \in [H,2H]$, where $T^{\delta/6} < H \ll T^{(\sigma-L)/2}$ is some parameter. We can never exclude the existence of one such fraction, so suppose that $\frac{u}{v}$ is a fraction in lowest terms satisfying $v \in [H,2H]$ and $|\log(u/qv)| \ll T^{-1+\delta/3}$. We can rewrite this condition as
\[ \left|q - \frac{u}{v}\right| \ll qT^{-1+\delta/3}. \]
Suppose further that $\frac{M'}{N'} \ne \frac{u}{v}$ is another fraction with $N' \in [H,2H]$. Then we have
\[ \left| q - \frac{M'}{N'} \right| \ge \left| \frac{u}{v} - \frac{M'}{N'} \right| - \left|q - \frac{u}{v}\right| \ge \frac{|uN'-vM'|}{4H^2} - O(qT^{-1+\delta/3}). \]
If $H^2 \le  \frac{c^2 T^{1-\delta/3}}{q}$ for some sufficiently small constant $c$, this approximation cannot satisfy $|\log (M' / qN')|
\ll T^{-1+\delta/3}$ since $|uN'-vM'| \ge 1$ by coprimality and distinctness (where $c$ depends on this implicit constant). For such $H$, there can thus be at most one sufficiently close rational approximation $\frac{u}{v}$ with $v \in [H,2H]$. 

For larger values of $H$, we must have
\begin{equation}\label{dec12.1} |uN'-vM'| \ll q H^2 T^{-1+\delta/3}. \end{equation}
For a given $h$, the number of solutions $(M',N')$ to the equation $uN'-vM' = h$ is
$$ \ll 1+ \frac{Hq}{u} \ll 1, $$
so that the total number of fractions satisfying \eqref{dec12.1} and $N' \in [H,2H]$ must also be $\ll q H^2 T^{-1+\delta/3}$. Overall, this gives
\begin{align*}
    \Sigma_{\text{near}} &\ll \frac{T}{\sqrt q} (\log T)^2 \sum_{\substack{T^{\delta/6} < H \le c T^{1/2-L/2-\delta/6} \\ H \text{ dyadic}}} \frac{1}{H} + \sqrt q\, T^{\delta/3} (\log T)^2 \sum_{\substack{c T^{1/2-L/2-\delta/6} < H \ll T^{(\sigma-L)/2} \\ H \text{ dyadic}}} H \\
    &\ll \frac{T^{1-\delta/6}}{\sqrt{q}} (\log T)^2 + T^{\frac\sigma2+\frac\delta3} (\log T)^2
    \ll \frac{T^{1-\delta/6}}{\sqrt{q}} (\log T)^2,
\end{align*}
since $\sigma+L\leq 2-\delta$ by \eqref{K-supportConditionIrr1}. 
Together with the bounds for $\Sigma_{\text{far}}$ and the polar
terms, this proves the claim.
\end{proof}

\section{Unrestricted twisted \texorpdfstring{$n$}{n}-correlations: refining the diagonal contribution} \label{Section:RefiningDiagonal}

We now turn to the diagonal term arising from the previous section and perform further reductions that remove additional negligible contributions. For this purpose, given $\mathcal S=(\mathcal S_+,\mathcal S_-,\mathcal S_0) \in \Pi^*_n$ with $|\mathcal S_+|=r$ and $|\mathcal S_-|=s$, we seek an asymptotic formula for the quantity $D(T;\mathcal S,\phi)$ defined in Proposition~\ref{Prop3.1++}.

We begin by rewriting $D(T;\mathcal S,\phi)$ in a more transparent form, splitting the diagonal condition 
\begin{equation}\label{1apr.5}
    b \prod_{i\in\mathcal S_+} m_i = a \prod_{j\in\mathcal S_-} m_j
\end{equation}
into three identities according to the type of prime powers $m_j$: those coprime to $ab$, those supported on primes dividing $a$, and those supported on primes dividing $b$. Recall that $(a,b)=1$. In this section, we show that only certain configurations contribute to the main term. In particular, these are the cases in which the number of prime powers coprime to $ab$ is the same on both sides of \eqref{1apr.5}, and there are no prime factors of $a$ (resp. $b$) among the $m$-variables on the right-hand (resp. left-hand) side. 

Before embarking on the proof of the main result of this section, we need a preliminary lemma. We introduce the notation $\Lambda^{*v}$ for the $v$-fold Dirichlet convolution of the von Mangoldt function, defined by
\begin{equation}\label{11dec.1}
    \Lambda^{*v}(n) = \sum_{n=m_1\cdots m_v} \Lambda(m_1)\cdots \Lambda(m_v),
\end{equation}
with the convention $\Lambda^{*0}(n)=1$ if $n=1$ and $0$ otherwise.
We also use the shorthand notation $\Lambda^*(n)$ for $\Lambda^{*\omega(n)}(n)$, where $\omega(n)$ is the number of distinct prime factors of $n$. We will make use of the following upper bound for the convolution of the von Mangoldt function, which may be of independent interest.

\begin{lem}\label{LemmaConvolution}
    Let $r,s\in\mathbb N_0$ be fixed. Uniformly for $a = T^{O(1)}$ with $\omega(a) \le r$, we have
    $$ \frac{1}{(\log T)^r} \sum_{p|k \Rightarrow p|a} \frac{\Lambda^{*r}(ak) \Lambda^{*s}(k)}{k} 
    \ll \max_{\omega(a) \leq u \leq r} \frac{\Lambda^{*u}(a)}{(\log T)^u}
    \ll \prod_{p|a} \frac{\log p}{\log T}.$$
\end{lem}

\begin{proof}
    We begin by noting that
    \[ \Lambda^{*s}(k) = \sum_{m_1 \cdots m_s = k} \Lambda(m_1) \cdots \Lambda(m_s) \le \bigg( \sum_{m \, | \, k} \Lambda(m) \bigg)^s = (\log k)^s. \]
    Next, let us specify the prime factorizations
    \[ a = p_1^{\alpha_1} \cdots p_\ell^{\alpha_\ell} \qquad \text{and} \qquad k = p_1^{\beta_1} \cdots p_\ell^{\beta_\ell} \]
    with distinct primes $p_i$ and $\ell \le r$, as well as $\alpha_i \ge 1$ and $\beta_i \ge 0$. One verifies by counting the number of occurrences of $p_i$ in the von Mangoldt convolution that
    \begin{equation}\label{17nov.1} 
        \Lambda^{*r}(ak) = \sum_{\substack{v_1 + \dots + v_\ell = r \\ v_i \ge 1 }} \binom{r}{v_1; \dots; v_\ell} \prod_{i=1}^\ell \left( \binom{\alpha_i+\beta_i-1}{v_i-1} (\log p_i)^{v_i} \right). 
    \end{equation}
    Note that the multinomial coefficient here is bounded and thus
    \[ \frac{\Lambda^{*r}(ak)}{(\log T)^r} \ll \max_{\substack{v_1 + \dots + v_\ell = r \\ v_i \ge 1 }} \prod_{i=1}^\ell \left( \binom{\alpha_i+\beta_i-1}{v_i-1} \left(\frac{\log p_i}{\log T}\right)^{v_i} \right). \]
    The main issue that we have to deal with is the fact that $\alpha_i$ could potentially be large. We will thus split the primes into two index sets according to the size of $\alpha_i$, by setting
    \[ \mathcal{I} = \mathcal{I}(a) := \{ 1 \le i \le \ell : \alpha_i \le r \}. \]
    On $\mathcal{I}$, we then simply bound
    \[ \binom{\alpha_i+\beta_i-1}{v_i-1} \left(\frac{\log p_i}{\log T}\right)^{v_i} \ll (\alpha_i + \beta_i)^{v_i}\frac{\log p_i}{\log T} \ll (\log (k)+1)^{v_i} \frac{\log p_i}{\log T} \]
    using that $\beta_i \ll \log(k) + 1$.
    On $\mathcal{I}^c$, we certainly have $v_i \le r \le \alpha_i \le \alpha_i + \beta_i$ and hence
    \begin{equation*}\begin{split}
         \binom{\alpha_i+\beta_i-1}{v_i-1} \left(\frac{\log p_i}{\log T}\right)^{v_i} \ll (\alpha_i + \beta_i-1)^{v_i-1} \left(\frac{\log p_i}{\log T}\right)^{v_i} &\ll (\log (k)+1)^{v_i} \alpha_i^{v_i-1} \left(\frac{\log p_i}{\log T}\right)^{v_i} \\ &\ll (\log (k)+1)^{v_i} \binom{\alpha_i-1}{v_i-1} \left(\frac{\log p_i}{\log T}\right)^{v_i}.
    \end{split}\end{equation*}
    Plugging these bounds in, we deduce that
    \begin{equation}\begin{split}\label{MangoldtConvAux}
        \frac{1}{(\log T)^r} \sum_{p|k \Rightarrow p|a} \frac{\Lambda^{*r}(ak) \Lambda^{*s}(k)}{k} &\ll \sum_{p|k \Rightarrow p|a} \frac{(\log (k)+1)^{r+s}}{k}  \\& \times\max_{\substack{v_1 + \dots + v_\ell = r \\ v_i \ge 1 }} \prod_{i \in \mathcal{I}}\frac{\log p_i}{\log T} \prod_{i \in \mathcal{I}^c }  \binom{\alpha_i-1}{v_i-1}\left( \frac{\log p_i}{\log T}\right)^{v_i}.
    \end{split}\end{equation}
    But the second factor here has the shape of one of the summands of another von Mangoldt convolution power of $a$, namely
    \[ \prod_{i \in \mathcal{I}}\frac{\log p_i}{\log T} \prod_{i \in \mathcal{I}^c } \left( \binom{\alpha_i-1}{v_i-1} \left(\frac{\log p_i}{\log T}\right)^{v_i} \right) \ll \frac{\Lambda^{*u}(a) }{(\log T)^u} \]
    by setting
    \[ u = \sum_{i \in \mathcal I}1 + \sum_{i \in \mathcal{I}^c} v_i, \]
    with $v_1, \dots, v_\ell$ such that the maximum in \eqref{MangoldtConvAux}  is attained. This $u$ satisfies $\omega(a) = \ell \le u \le r$. Moreover, we can simply bound
    \[ \sum_{p \, | \, k \Rightarrow p \, | \, a} \frac{(\log (k)+1)^{r+s}}{k} \ll \sum_{p \, | \, k \Rightarrow p \, | \, a} \frac{1}{\sqrt{k}} = \prod_{p \, | \, a} \left( 1 - \frac{1}{\sqrt{p}} \right)^{-1} \ll 1, \]
    and the first claimed $\ll$ follows.

    For the second bound, employing $\omega(a)\leq u \leq r$ and $\binom{\alpha_i-1}{v_i-1} \leq \alpha_i^{v_i-1}$, the formula~\eqref{17nov.1} for $\Lambda^{*u}(a)$ yields
    \begin{align*} 
        \Lambda^{*u}(a) 
        &\leq \sum_{\substack{v_1 + \dots + v_{\omega(a)} = u \\ v_i \ge 1 }} \binom{u}{v_1; \dots; v_{\omega(a)}} \prod_{i=1}^{\omega(a)} \left( \alpha_i^{v_i-1} (\log p_i)^{v_i} \right) \\
        &\ll \sum_{\substack{v_1 + \dots + v_{\omega(a)} = u \\ v_i \ge 1 }} \binom{u}{v_1; \dots; v_{\omega(a)}} \prod_{i=1}^{\omega(a)} \left( (\log T)^{v_i-1} \log p_i \right),
    \end{align*}
    since $ \alpha_i^{v_i-1} (\log p_i)^{v_i-1} \le(\log a)^{v_i-1}\ll(\log T)^{v_i-1}$. Multiplying over $i$, we finally obtain
    \begin{align*} 
        \Lambda^{*u}(a) 
        &\ll (\log T)^{u-\omega(a)} \prod_{p|a} \log p 
        = (\log T)^{u} \prod_{p|a}\frac{\log p}{\log T}.
    \end{align*}
\end{proof}

We are now ready for the main proposition of this section.

\begin{prop}\label{LemmaD1}
    Fix $\delta>0$, let $q=\frac{a}{b} \in \mathbb Q$ with $(a,b)=1$, $\omega(a)+ \omega(b) \le n$, as well as $ab \ll T^{\sigma}$, and $\phi$ satisfying Hypothesis~\ref{K-supportCondition}.
    Then we have 
    \begin{align*} 
        C_n^{(q)}(f,T) 
        = \frac{N(T)}{\sqrt{ab}} \sum_{\substack{\mathcal S \in \Pi^*_n \\ \mathcal S=(\mathcal S_+,\mathcal S_-,\mathcal S_0)}}  M(T; \mathcal S,\phi) \bigg( k(\mathbf{h}) + O\bigg(\frac{1}{\log T}\bigg) \bigg) 
        + O \bigg( \frac{T}{\sqrt{ab}} \prod_{p|ab} \frac{\log p}{\log T} \bigg),
    \end{align*}
    where 
    \begin{equation}\begin{split}\label{2apr.6} 
        M(T;\mathcal S,\phi)
        = \left( \frac{-1}{\log T} \right)^{|\mathcal S_+|+|\mathcal S_-|} &\sum_{u=0}^{c} \ \
        \sum_{\substack{\mathcal I \subseteq \mathcal S_+, \mathcal J \subseteq \mathcal S_- \\ |\mathcal I|= |\mathcal J|= u}}   \
        \sum_{\substack{ (m_{i'})_{i'\in\mathcal S_+ \setminus \mathcal I}  \\ \prod_{i'} m_{i'} = a }} \prod_{i'}\Lambda(m_{i'}) 
        \sum_{\substack{ (m_{j'})_{j'\in\mathcal S_- \setminus \mathcal J} \\ b= \prod_{j'} m_{j'} }} \prod_{j'}\Lambda(m_{j'}) \\
        &\quad \times \sum_{\substack{ (m_{i})_{i\in\mathcal I} , (m_{j})_{j\in\mathcal J} \\ \text{coprime to } ab \text{ s.t.} \\ \prod_i m_i = \prod_j m_j}} \frac{\prod_{i\in \mathcal I}\Lambda(m_{i}) \prod_{j\in \mathcal J}\Lambda(m_{j})}{\prod_{i\in \mathcal I}\sqrt{m_{i}} \prod_{j\in \mathcal J}\sqrt{m_{j}}} \phi^{(q)}(X_{\mathcal S}(m))
    \end{split}\end{equation}  
    with $c := \min\{|\mathcal S_+|-\omega(a),|\mathcal S_-|-\omega(b)\}$ and $X_{\mathcal S}(m)$ as in~\eqref{2apr.5}.
\end{prop}

\begin{proof}
    We begin by approximating $C_n^{(q)}(f,T)$ using Proposition~\ref{Prop3.1++} and temporarily fix $\mathcal{S}$, with $|\mathcal S_+| = r$ and $|\mathcal S_-| = s$.
    
    Then we split the prime powers $m_j$ according to whether they are divisible by a prime factor of neither $a$ nor $b$, by a prime factor of $a$, or by a prime factor of $b$. Since $(a,b)=1$, this gives labeled partitions $(\mathcal I_1,\mathcal I_2,\mathcal I_3)\in\Pi^*(\mathcal S_+)$ and $(\mathcal J_1,\mathcal J_2,\mathcal J_3)\in\Pi^*(\mathcal S_-)$, with cardinalities (say) $r_1,r_2,r_3$ and $s_1,s_2,s_3$, respectively.
    In this language, the condition \eqref{1apr.5} induces three equalities:
    \begin{align}\label{1apr.8}
        \prod_{i\in \mathcal I_1} m_i &= \prod_{j\in \mathcal J_1} m_j  \quad \;\;\, \text{ with } (m_j,ab)=1 \; \text{ for } j\in \mathcal I_1\cup \mathcal J_1,\\ \label{1apr.9}
        \prod_{i\in \mathcal I_2} m_i &= a\prod_{j\in \mathcal J_2} m_j  \quad \text{ with } p|m_j \Rightarrow p|a \;\; \text{ for } j\in \mathcal I_2\cup \mathcal J_2, \\ \label{1apr.10}
        b \prod_{i\in \mathcal I_3} m_i &=  \prod_{j\in \mathcal J_3} m_j \quad \;\;\, \text{  with } p|m_j \Rightarrow p|b \;\; \text{ for } j\in \mathcal I_3\cup \mathcal J_3, 
    \end{align}
    together with the size conditions inherited from \eqref{1apr.4}
    \begin{align}\label{2apr.1}
        &m_j\ll T^{(\sigma+L)/2} \quad \forall j\in \mathcal S_+\cup \mathcal S_-, \\ \label{2apr.2}
        &\prod_{i\in \mathcal S_+} m_i \; \prod_{j\in \mathcal S_-} m_{j} \ll T^{\sigma}.
    \end{align}
    We can therefore write $D(T;\mathcal S,\phi)$ as follows:
    \begin{align*} 
        D(T;\mathcal S,\phi)
        = \bigg(\frac{-1}{\log T} \bigg)^{r+s} \sum_{\substack{r=r_1+r_2+r_3 \\ s=s_1+s_2+s_3}} 
        &\sum_{\substack{(\mathcal I_1,\mathcal I_2,\mathcal I_3) \in \Pi^*(\mathcal S_+) \\ (\mathcal J_1,\mathcal J_2,\mathcal J_3)\in \Pi^*(\mathcal S_-) \\ |\mathcal I_\ell|=r_\ell, \; |\mathcal J_\ell|=s_\ell}}  
        \sum_{\substack{ (m_{j})_{j\in\mathcal S_+\cup\mathcal S_-} \\ \text{s.t.} \eqref{1apr.8}\text{--}\eqref{2apr.2} }} \frac{\prod_{j\in \mathcal S_+\cup  \mathcal S_-}\Lambda(m_{j})}{\prod_{j\in \mathcal S_+ \cup \mathcal S_-}\sqrt{m_{j}}} \phi^{(q)}(X_{\mathcal S}(m)).
    \end{align*}
    
    We now isolate the contribution of the configurations with $r_1=s_1$ ($=u$, say) and $r_3=s_2=0$, which will constitute the main term. We will then show that the remaining configurations contribute only to the error term. With this in mind, we write
    \begin{align*}
        D(T;\mathcal S,\phi) 
        = \frac{1}{\sqrt{ab}} M(T;\mathcal S,\phi)
        + O(D_1(T;\mathcal S,\phi))
        + O(D_2(T;\mathcal S,\phi)),
    \end{align*}
    where $M(T;\mathcal S,\phi)$ is defined in \eqref{2apr.6},
    \begin{align*} 
        D_1(T;\mathcal S,\phi)
        := \frac{(\log T)^{-r-s}}{\sqrt{ab}}  \max_{\substack{r=r_1+r_2+r_3 \\ s=s_1+s_2+s_3 \\ r_1 \neq s_1}} 
        & \sum_{\substack{h,k\geq 1 \\ p|h \Rightarrow p|b \\ p|k \Rightarrow p|a}} \frac{\Lambda^{*r_3}(h) \Lambda^{*s_3}(bh)}{h} \frac{\Lambda^{*r_2}(ak) \Lambda^{*s_2}(k)}{k} \\ 
        & \times \sum_{\substack{abm_1 \cdots m_{r_1+s_1}\ll T^2  \\ m_1 \cdots m_{r_1} = m_{r_1+1} \cdots m_{r_1+s_1} }} \frac{\Lambda(m_1)  \cdots \Lambda(m_{r_1+s_1})}{\sqrt{m_{1} \cdots m_{r_1+s_1}}}.
    \end{align*}
    and
    \begin{align*} 
        D_2(T;\mathcal S,\phi)
        := \frac{(\log T)^{-r-s}}{\sqrt{ab}}  \max_{\substack{r=r_1+r_2+r_3 \\ s=s_1+s_2+s_3 \\ r_3 +s_2 > 0}} 
        & \sum_{\substack{h,k\geq 1 \\ p|h \Rightarrow p|b \\ p|k \Rightarrow p|a}} \frac{\Lambda^{*r_3}(h) \Lambda^{*s_3}(bh)}{h} \frac{\Lambda^{*r_2}(ak) \Lambda^{*s_2}(k)}{k} \\ 
        & \times \sum_{\substack{abm_1 \cdots m_{r_1+s_1}\ll T^2  \\ m_1 \cdots m_{r_1} = m_{r_1+1} \cdots m_{r_1+s_1} }} \frac{\Lambda(m_1)  \cdots \Lambda(m_{r_1+s_1})}{\sqrt{m_{1} \cdots m_{r_1+s_1}}}.
    \end{align*}
    Note that all the variables of summation $m_j$ above are restricted to the size conditions \eqref{2apr.1} and \eqref{2apr.2}. Moreover, we remark that to simplify the expressions for the error terms $D_1(T;\mathcal S,\phi)$ and $D_2(T;\mathcal S,\phi)$, we used the boundedness of $\phi$ and the elementary identities:
    $$ \sum_{\substack{\prod_{i\in \mathcal I_2}m_i = a\prod_{j\in \mathcal J_2}m_j \\ p|m_j \Rightarrow p|a }} \frac{\prod_{i\in \mathcal I_2}\Lambda(m_i) \prod_{j\in \mathcal J_2}\Lambda(m_j)}{\prod_{i\in \mathcal I_2}\sqrt{m_i} \prod_{j\in \mathcal J_2}\sqrt{m_j}} 
    = \frac{1}{\sqrt{a}} \sum_{\substack{k\geq 1 \\ p|k \Rightarrow p|a}} \frac{\Lambda^{*r_2}(ak) \Lambda^{*s_2}(k)}{k},$$
    and
    $$ \sum_{\substack{ b \prod_{i\in \mathcal I_3}m_i = \prod_{j\in \mathcal J_3}m_j \\ p|m_j \Rightarrow p|b }} \frac{\prod_{i\in \mathcal I_3}\Lambda(m_i) \prod_{j\in \mathcal J_3}\Lambda(m_j)}{\prod_{i\in \mathcal I_3}\sqrt{m_i} \prod_{j\in \mathcal J_3}\sqrt{m_j}} 
    = \frac{1}{\sqrt{b}} \sum_{\substack{h\geq 1 \\ p|h \Rightarrow p|b}} \frac{\Lambda^{*r_3}(h) \Lambda^{*s_3}(bh)}{h}.$$
    
    To upper bound the remaining $m$-sums in the error terms $D_1(T;\mathcal S, \phi)$ and $D_2(T;\mathcal S, \phi)$, we appeal to \cite[Lemma 3.9]{RS1}, which states that
    \begin{align}\label{2apr.3}
        \sum_{\substack{m_1 \cdots m_{r_1+s_1}\ll T^2  \\ m_1 \cdots m_{r_1} = m_{r_1+1} \cdots m_{r_1+s_1} }} \frac{\Lambda(m_1)  \cdots \Lambda(m_{r_1+s_1})}{\sqrt{m_{1} \cdots m_{r_1+s_1}}} 
        \ll \begin{cases} (\log T)^{2\min (r_1,s_1)} & \text{if } r_1=s_1 \\ (\log T)^{2\min(r_1,s_1)-2} & \text{if } r_1\neq s_1.
        \end{cases}
    \end{align}
    Applying \eqref{2apr.3} to the inner sum in the definition of $D_1(T;\mathcal S,\phi)$, we obtain
    \begin{align*} 
        D_1(T;\mathcal S,\phi)
        &\ll \frac{(\log T)^{-r-s}}{\sqrt{ab}}  \max_{\substack{ r_1+r_2+r_3 = r \\ s_1+s_2+s_3 = s }} (\log T)^{r_1+s_1-1} \\
        & \qquad \times \sum_{\substack{h\geq 1 \\ p|h \Rightarrow p|b }} \frac{\Lambda^{*r_3}(h) \Lambda^{*s_3}(bh)}{h} 
        \sum_{\substack{k\geq 1 \\ p|k \Rightarrow p|a}}\frac{\Lambda^{*r_2}(ak) \Lambda^{*s_2}(k)}{k}
        \ll \frac{(\log T)^{-1}}{\sqrt{ab}}  \prod_{p|ab} \frac{\log p}{\log T},
    \end{align*}
    by an application of Lemma~\ref{LemmaConvolution}.

    Similarly, applying \eqref{2apr.3} and Lemma~\ref{LemmaConvolution} to $D_2(T;\mathcal S,\phi)$, we have
    \begin{align*} 
        D_2(T;\mathcal S,\phi)
        &\ll \frac{(\log T)^{-r-s}}{\sqrt{ab}}  \max_{\substack{r=r_1+r_2+r_3 \\ s=s_1+s_2+s_3 \\ r_3 +s_2 > 0}} (\log T)^{s_3+r_2+2\min(r_1,s_1)}
        \max_{\substack{\omega(a)\leq f \leq r_2 \\ \omega(b)\leq \ell \leq s_3}} \frac{\Lambda^{*f}(a) \Lambda^{*\ell}(b)}{(\log T)^{f+\ell}}\\
        &\ll \frac{1}{\sqrt{ab}}  \max_{\substack{r=r_1+r_2+r_3 \\ s=s_1+s_2+s_3 \\ r_3 +s_2 > 0}} \frac{1}{(\log T)^{r_3+s_2}}
        \max_{\substack{\omega(a)\leq f \leq r_2 \\ \omega(b)\leq \ell \leq s_3}} \frac{\Lambda^{*f}(a) \Lambda^{*\ell}(b)}{(\log T)^{f+\ell}}\\
        &\ll \frac{(\log T)^{-1}}{\sqrt{ab}}          \max_{\substack{\omega(a)\leq f \leq r \\ \omega(b)\leq \ell \leq s}} \frac{\Lambda^{*f}(a) \Lambda^{*\ell}(b)}{(\log T)^{f+\ell}}
        \ll \frac{(\log T)^{-1}}{\sqrt{ab}}  \prod_{p|ab} \frac{\log p}{\log T}.
    \end{align*}
    Summing now over all possibilities of $\mathcal{S}$ (and thus also over $r$ and $s$), this gives the claim upon noting that if $\omega(a) + \omega(b) \le n$ then the error term coming from Proposition~\ref{Prop3.1++} can be absorbed into the final error term. 
\end{proof}

\section{Unrestricted twisted \texorpdfstring{$n$}{n}-correlations: the main term}\label{Section:MainTerm}

The goal of this section is to derive a precise asymptotic formula for the main term $M(T;\mathcal S,\phi)$ defined in \eqref{2apr.6}. Combined with Proposition~\ref{LemmaD1}, this yields an asymptotic formula for $C_n^{(q)}(f,T)$. We first apply partial summation to evaluate the innermost sum appearing on the second line of \eqref{2apr.6}.

\begin{lem}\label{LemmaMT.1}
    Fix $\delta>0$, let $q=\frac{a}{b}\in\mathbb Q$ with $(a,b)=1$ and $\omega(a)+\omega(b) \le n$, and  $\phi$ satisfying Hypothesis~\ref{K-supportCondition}.
    Let $\mathcal S = (\mathcal S_+, \mathcal S_-, \mathcal S_0) \in \Pi^*_n$, and let $\mathcal I \subseteq \mathcal S_+$, $\mathcal J\subseteq \mathcal S_-$ be two sets of indices of cardinality $|\mathcal I| = |\mathcal J| = u$ with $\mathcal I=\{i_1,\dots, i_u\}$. Moreover, fix prime powers $(m_{i'})_{i'\in\mathcal S_+ \setminus \mathcal I}$ and $(m_{j'})_{j'\in \mathcal S_- \setminus \mathcal J}$.
     Then, uniformly for $ab=T^{O(1)}$, we have
    \begin{align*} 
        \frac{1}{(\log T)^{2u}}\sum_{\substack{ (m_{i})_{i\in\mathcal I} , (m_{j})_{j\in\mathcal J} \\ \mathrm{coprime \; to \; } ab \mathrm{\; s.t.\;} \\ \prod_{i\in\mathcal I} m_i = \prod_{j\in\mathcal J} m_j}} & \frac{\prod_{i\in \mathcal I}\Lambda(m_{i}) \prod_{j\in \mathcal J}\Lambda(m_{j})}{\prod_{i\in \mathcal I}\sqrt{m_{i}} \prod_{j\in \mathcal J}\sqrt{m_{j}}} \phi^{(q)}(X_{\mathcal S}(m)) \\
        &= \sum_{\substack{\sigma: \mathcal I\to \mathcal J \\ \mathrm{bijection}}} \int_{[0,1]^u} y_1 \cdots y_u \, \phi^{(q)}(\tilde X_{\mathcal S,\sigma}(y,m)) dy +O\bigg(\frac{1}{\log T}\bigg)
    \end{align*}
    where
    \begin{align*}
        \tilde X_{\mathcal S,\sigma}(y,m) = (\tilde X_1,\dots, \tilde X_n),
        \quad 
        \tilde X_i = \begin{cases}
        -\frac{\log m_i}{\log T} & \text{if } i\in \mathcal S_+ \setminus \mathcal I \\
        \frac{\log m_i}{\log T} & \text{if } i\in \mathcal S_- \setminus \mathcal J \\
        -y_t & \text{if } i=i_t\in \mathcal I \\
        y_t & \text{if } i= \sigma(i_{t})\in \mathcal J \\
        0 & \text{if } i\in \mathcal S_0.
    \end{cases}
    \end{align*}
\end{lem}

Note that the sum in the statement of the above lemma runs over $m_j$ for $j\in \mathcal I\cup \mathcal J$, while the $m_j$ with $j\in (\mathcal S_+ \setminus \mathcal I) \cup (\mathcal S_-\setminus \mathcal J)$ are fixed. In particular, the dependence on $m$ in the definition of $\tilde X_{\mathcal S,\sigma}(y,m)$ is only through the remaining $m_j$ with $j\in (\mathcal S_+ \setminus \mathcal I)\cup (\mathcal S_- \setminus \mathcal J)$.

\begin{proof}
    We begin by noting that the condition $(m_j,ab)=1$ for all $j\in \mathcal I\cup \mathcal J$ may be removed. Indeed, if there exists an index $i$ such that $m_i$ is a power of a prime dividing $ab$, then the corresponding prime must appear on both sides. By \eqref{2apr.3}, the sum over variables $m_i$ coprime to $ab$ is $\ll (\log T)^{2u-2}$. The reduction then follows by noting that
    \[ \sum_{p \, | \, m \Rightarrow p \, | \, ab} \frac{(\log m)^\ell}{m} \ll_\ell 1, \]
    where $\ell$ is the (bounded) number of variables dividing $ab.$

    The rest of the proof essentially follows that of \cite[Lemma 3.10]{RS1}. One notes that by \cite[Lemma 3.8]{RS1}, only distinct primes (no repetitions and not higher powers either) contribute to the main term. 
    Since all the primes are distinct, the condition $\prod_i p_i = \prod_j p_j$ implies that the primes $(p_i)_{i\in\mathcal I}$ are a permutation of the primes $(p_j)_{j\in\mathcal J}$. Hence, we can write the left-hand side as
    \begin{align*} 
        \frac{1}{(\log T)^{2u}} \sum_{\substack{ (p_{i})_{i\in\mathcal I} \\ \text{distinct}}} \frac{\prod_{i\in \mathcal I}(\log p_{i})^2}{\prod_{i\in \mathcal I} p_{i}} 
        \sum_{\substack{ \sigma: \mathcal I \to \mathcal J \\ \text{bijection} }} \phi^{(q)}(X_{\mathcal S,\sigma}(p,m))
        + O\bigg(\frac{1}{\log T}\bigg),
    \end{align*}
    where $(X_{\mathcal S,\sigma}(p,m))_\ell$ equals $(X_{\mathcal S}(m))_\ell$ if $\ell\not\in \mathcal I \cup \mathcal J$, $-\frac{\log p_i}{\log T}$ if $\ell = i \in \mathcal I$, and $\frac{\log p_{i}}{\log T}$ if $\ell =\sigma(i) \in \mathcal J$.
    
    Finally, we employ the prime number theorem in the following form: for $F\in C^1([0,1])$, 
    $$ \sum_{p\leq T} \frac{(\log p)^2}{p} F \bigg(\frac{\log p}{\log T} \bigg) = (\log T)^2 \int_0^1 yF(y)dy +O(\log T). $$
    The claim follows by partial summation, upon noting that the condition of primes being distinct can be omitted, as the error term of the same size is already accounted for.
\end{proof}

Summing over all labeled partitions $\mathcal S \in\Pi^*_n$ and rearranging the sums, we deduce the main result of this section.

\begin{prop}\label{Prop4.2}
    Fix $\delta>0$, let $q=\frac{a}{b}\in \mathbb Q$ with $(a,b)=1$, $\omega(a)+\omega(b)\leq n$, as well as $ab \ll T^{\sigma}$, and $\phi$ satisfying Hypothesis~\ref{K-supportCondition}.
    Then, we have
    \begin{align*} 
        C_n^{(q)}(f,T) 
        &= \frac{N(T) k(\mathbf{h})}{\sqrt{ab}} \sum_{(\mathcal A, \mathcal B, \mathcal C) \in \Pi^*_n } 
        \sum_{\substack{ (m_i)_{i\in \mathcal A} \\ a=\prod_{i\in\mathcal A} m_i }} \prod_{i\in \mathcal A} \frac{-\Lambda(m_i)}{\log T}
        \sum_{\substack{(m_j)_{j\in \mathcal B} \\ b=\prod_{j\in\mathcal B} m_j }} \prod_{j\in \mathcal B} \frac{-\Lambda(m_j)}{\log T} \\
        & \qquad \times \sum_{u=0}^{\lfloor \frac12 |\mathcal C|\rfloor} 
        \sum_{\substack{(i_t,j_t)\\ 1 \le t \le u }} \int_{\mathbb{R}^u} |y_1 \cdots y_u| \, \phi^{(q)}( Z(y,m)) dy 
        +  O \bigg( \frac{T}{\sqrt{ab}} \prod_{p|ab} \frac{\log p}{\log T} \bigg),
    \end{align*}
    where the $(i_t,j_t)$-sum above is taken over all sets of $u$ disjoint pairs of indices $i_t < j_t$ in $\mathcal C$, and
    \begin{align}\label{3apr.1} 
        Z(y,m):= Z(y,m,\mathcal A,\mathcal B,(i_t,j_t)_t) = (Z_1,\dots, Z_n),
        \quad 
        Z_{\ell} = \begin{cases}
        -\frac{\log m_\ell}{\log T}, & \text{if } \ell\in \mathcal A, \\
        \frac{\log m_\ell}{\log T}, & \text{if } \ell\in \mathcal B, \\
        -y_t, & \text{if } \ell=i_t, \\
        y_t, & \text{if } \ell=j_t, \\
        0, & \text{else. }
    \end{cases}
    \end{align}
\end{prop}

\begin{proof}
    Plugging the above lemma into Proposition~\ref{LemmaD1} yields
    \begin{align*} 
        C_n^{(q)}(f,T)
        &= \frac{N(T) k(\mathbf{h})}{\sqrt{ab}} \sum_{\substack{ \mathcal S \in \Pi^*_n \\ \mathcal S=(\mathcal S_+, \mathcal S_-, \mathcal S_0)}}   \sum_{u=0}^{c} \frac{(\log T)^{2u}}{(-\log T)^{r+s}} 
        \sum_{\substack{\mathcal I \subseteq \mathcal S_+, \mathcal J \subseteq \mathcal S_- \\ |\mathcal I|= |\mathcal J|= u}}  
        \sum_{\substack{ (m_{i})_{i\in\mathcal S_+ \setminus \mathcal I} \\ a= \prod_{i} m_{i} }} \prod_{i}\Lambda(m_{i})\\ 
        &\times \sum_{\substack{ (m_{j})_{j\in\mathcal S_- \setminus \mathcal J}  \\ b= \prod_{j} m_{j} }} \prod_{j}\Lambda(m_{j}) 
        \sum_{\substack{ \sigma: \mathcal I\to \mathcal J \\ \text{bijection}}} \int_{[0,1]^u} y_1 \cdots y_u \, \phi^{(q)}(\tilde X_{\mathcal S,\sigma}(y,m)) dy 
        + O \bigg( \frac{T}{\sqrt{ab}} \prod_{p|ab} \frac{\log p}{\log T} \bigg),
    \end{align*}
    where $c:=\min(|\mathcal S_+|-\omega(a),|\mathcal S_-|-\omega(b))$.  
    In obtaining the above formula, the error term from Lemma~\ref{LemmaMT.1} was bounded by Lemma~\ref{LemmaConvolution}, as in the proof of Proposition~\ref{LemmaD1}; the same bound also absorbs the term $O(1/\log T)$ of Proposition~\ref{LemmaD1}.

     We exchange the order of summation and rename $\mathcal A=\mathcal S_+ \setminus \mathcal I$ (resp. $\mathcal B=\mathcal S_- \setminus \mathcal J$). This yields
    \begin{align*}
        C_n^{(q)}(f,T) 
        = \frac{N(T) k(\mathbf{h})}{\sqrt{ab}} &\sum_{\substack{\mathcal A, \mathcal B \subseteq \{1,\dots,n\} \\ \text{disjoint}}} 
        \sum_{\substack{ (m_i)_{i\in \mathcal A} \\ a=\prod_{i\in\mathcal A} m_i }} \prod_{i\in \mathcal A} \frac{-\Lambda(m_i)}{\log T}
        \sum_{\substack{(m_j)_{j\in \mathcal B} \\ b=\prod_{j\in\mathcal B} m_j }} \prod_{j\in \mathcal B} \frac{-\Lambda(m_j)}{\log T}  \\
        &\times \sum_{u=0}^{\lfloor\frac{n-|\mathcal A|-|\mathcal B|}{2}\rfloor} 
        \sum_{\substack{\mathcal I,\mathcal J\subseteq \{1,\dots,n\} \setminus (\mathcal A \cup \mathcal B) \\ \text{disjoint s.t. } |\mathcal I|=|\mathcal J|=u}} \sum_{\substack{\sigma: \mathcal I\to \mathcal J \\ \text{bijection}}} \int_{[0,1]^u} y_1 \cdots y_u \phi^{(q)}(Z(y,m)) dy \\  
        &+ O \bigg( \frac{T}{\sqrt{ab}} \prod_{p|ab} \frac{\log p}{\log T} \bigg),
    \end{align*}
    subject to the constraints
    \begin{align*}\begin{cases}
        m_j\ll T^{(\sigma+L)/2} \quad \forall j\in \mathcal A \cup \mathcal B \\
        \prod_{i\in \mathcal A} m_i \; \prod_{j\in \mathcal B} m_{j} \ll T^{\sigma}. \end{cases}
    \end{align*}
    which may be omitted, since $ab \ll T^{\sigma}$. 

    Writing $\mathcal I=\{i_1,\dots,i_u\}$ and $\mathcal J=\{j_1,\dots,j_u\}$ with $j_t=\sigma(i_t)$, each unordered pair $\{i_t,j_t\}$ occurs both as $(i_t,j_t)$ and as $(j_t,i_t)$, and switching two elements $i_t$ and $j_t$ corresponds to replacing $y_t$ by $-y_t$. 
    Summing over $\mathcal I, \mathcal J$ and the bijections $\sigma$ therefore amounts to summing over collections of $u$ disjoint pairs $i_t<j_t$ and integrating $|y_1 \cdots y_u|$ against $\phi^{(q)}$ over the cube $[-1,1]^u$. The range of integration can then be extended to $\mathbb R^u$ since the support of $\phi^{(q)}$ is contained in $K(\sigma)$ with $\sigma<2$, which forces $|y_t|\leq \sigma/2<1$.
\end{proof}

\section{Moving to distinct zeros and proofs of the main results}\label{Section:Distinct}

The twisted $n$-level correlation $R_n^{(q)}(f,T)$ is defined in~\eqref{25nov.4} by the same sum as $C_n^{(q)}(f,T)$, with the restriction that the summation is taken over distinct indices.
In particular, $R_n^{(q)}(f,T)$ is obtained from $C_n^{(q)}(f,T)$ by
excluding the contributions from all diagonals, which represent lower-order correlations. 

In this section, we derive the expression for $R_n^{(q)}(f,T)$ via a combinatorial sieving argument. To this end, following the approach of Rudnick--Sarnak \cite[Section 4]{RS1}, we introduce the necessary set-theoretic notation. Given a set partition $\underline F=[F_1,\dots, F_\nu]\in \Pi_n$, 
we have an embedding $\iota_{\underline F}: \mathbb R^\nu \to \mathbb R^n$
given by $\iota_{\underline F}(x_1,\dots, x_\nu) = (y_1,\dots, y_n)$, where $y_\ell = x_j$ if $\ell \in F_j$. Furthermore, we denote by $\iota_{\underline F}^*$ the pullback map induced by $\iota_{\underline F}$, i.e. $\iota_{\underline{F}}^*f = f \circ \iota_{\underline{F}}$.

For convenience, in the following we employ the shorthand $\tilde\gamma$ for the normalized zeros with mean spacing equal to one; more precisely $\tilde\gamma = \gamma \log T/2\pi$. Define 
$$C_{\underline{F}}^{(q)}(f,T) 
:= \sum_{\gamma_1,\dots, \gamma_{\nu}} \bigg( \prod_{j=1}^\nu  \prod_{\ell \in F_j} h_\ell \Big(\frac{\gamma_j}{T}\Big) \bigg) q^{\frac{i}{n} \sum_{j=1}^{\nu} |F_j|\gamma_j} f\big( \iota_{\underline F}( \tilde\gamma_1,\dots, \tilde\gamma_\nu  ) \big) $$
and
$$R_{\underline{F}}^{(q)}(f,T) 
:= \sum_{\substack{\gamma_1,\dots, \gamma_{\nu} \\ \mathrm{all \; distinct}}} \bigg( \prod_{j=1}^\nu \prod_{\ell \in F_j} h_\ell\Big(\frac{\gamma_j}{T}\Big) \bigg) q^{\frac{i}{n} \sum_{j=1}^{\nu} |F_j|\gamma_j} f\big( \iota_{\underline F}( \tilde\gamma_1,\dots, \tilde\gamma_\nu) \big ). $$
By M\"{o}bius inversion, one has
\begin{equation}\label{21april.1}
    R_n^{(q)}(f,T) = \sum_{\underline F \in \Pi_n} \mu(\underline F) C_{\underline F}^{(q)}(f,T),
\end{equation} 
where
$$ \mu(\underline F) = \prod_{j=1}^{\nu} (-1)^{|F_j|-1} (|F_j|-1)! $$
is the M\"{o}bius function on the lattice of set partitions (ordered by refinement). 

\begin{prop}\label{PropC_F}
    Fix $\delta>0$, let $q=\frac{a}{b}\in \mathbb Q$ with $(a,b)=1$, $\omega(a)+\omega(b)\leq n$, as well as $ab \ll T^{\sigma}$, and $\phi$ satisfying Hypothesis~\ref{K-supportCondition}.
    Let $\underline F = [F_1, \dots, F_\nu]$ be a set partition of $\{1, \dots, n\}$. We have
    \begin{align*}
        C_{\underline{F}}^{(q)}(f,T) &= \frac{N(T) k(\mathbf{h})}{\sqrt{ab}} \sum_{\substack{(\tilde{\mathcal A}, \tilde{\mathcal B}, \tilde{\mathcal C}) \in \Pi^*_\nu} }
        \sum_{\substack{ (m_i)_{i\in \tilde{\mathcal A}} \\ a=\prod_{i\in\tilde{\mathcal A}} m_i }} \prod_{i\in \tilde{\mathcal A}} \frac{-\Lambda(m_i)}{\log T}
        \sum_{\substack{(m_j)_{j\in \tilde{\mathcal B}} \\ b=\prod_{j\in\tilde{\mathcal B}} m_j }} \prod_{j\in \tilde{\mathcal B}} \frac{-\Lambda(m_j)}{\log T}  \\
        &\qquad\times \sum_{u=0}^{\lfloor \frac12 |\tilde{\mathcal C}|\rfloor} 
        \sum_{\substack{(i_t,j_t)\\ 1 \le t \le u }} 
        \int_{\mathbb{R}^u} |y_1 \cdots y_u| \, \phi_{\underline{F}}^{(q)}( Z(y,m)) dy 
        +  O \bigg( \frac{T}{\sqrt{ab}} \prod_{p|ab} \frac{\log p}{\log T} \bigg),
    \end{align*}
    where
    \begin{equation*}
        \phi_{\underline{F}}^{(q)}(\xi_1,\dots,\xi_\nu) = \int_{\mathbb{R}^n} \prod_{j=1}^\nu \delta \Big( \xi_j - \sum_{\ell \in F_j} w_{\ell} \Big) \phi^{(q)}(w) dw,
    \end{equation*}  
    and $Z(y,m) = Z(y,m,\tilde{\mathcal A},\tilde{\mathcal B},(i_t,j_t)_t)$ is as in \eqref{3apr.1}.
\end{prop}

\begin{proof}
    Denote
    $$ c=(c_1,\dots, c_\nu), \qquad \text{ with } 
    c_j = \frac{|F_j|}{n} - \frac{1}{\nu}$$
    so that $\sum_j c_j=0$, and let
    \begin{equation}\label{19nov.2}     
        f_{\underline{F}}(x) :=
        \int_{\mathbb R^\nu} \phi_{\underline{F}}(\xi+Lc) \delta(\xi_1+\dots+ \xi_\nu) e(-x\cdot \xi)d\xi
    \end{equation}
    with
    \begin{equation*}
        \phi_{\underline{F}}(\xi_1,\dots,\xi_\nu) = \int_{\mathbb{R}^n} \prod_{j=1}^\nu \delta \Big( \xi_j - \sum_{\ell \in F_j} w_{\ell} \Big) \phi(w) dw,
    \end{equation*}
    Note that
    \begin{align*}
       f_{\underline{F}}(x) 
       &= \int_{\mathbb R^\nu} \int_{\mathbb R^n} \prod_{j=1}^\nu \delta\bigg( \xi_j +Lc_j - \sum_{\ell\in F_j} w_{\ell}\bigg) \phi(w)dw \delta(\xi_1+\dots+ \xi_\nu) e(-x\cdot \xi) d\xi \\
       &= \int_{\mathbb R^n} \prod_{j=1}^\nu \bigg( \int_{\mathbb R} \delta\bigg( \xi_j + Lc_j - \sum_{\ell\in F_j} w_{\ell}\bigg) e(-x_j\xi_j) d\xi_j\bigg) \phi(w)\delta(w_1+\dots+ w_n)  dw  \\
       &= e\bigg(L\sum_{j=1}^\nu x_jc_j\bigg) \int_{\mathbb R^n}  \phi(w) \delta(w_1+\dots+ w_n) e\bigg(- \sum_{j=1}^\nu x_j \sum_{\ell\in F_j}w_{\ell} \bigg) dw
       = f(\iota_{\underline{F}}(x)) e(Lx\cdot c).
    \end{align*}
    Taking test functions $\prod_{\ell \in F_j} h_\ell$ in the definition of $C_\nu^{(q)}$, this implies
    \begin{equation}\begin{split}\label{19nov.1}
        C_\nu^{(q)}(f_{\underline{F}},T) 
        &= \sum_{\gamma_1,\dots, \gamma_\nu} \prod_{j=1}^\nu \bigg( \prod_{i\in F_j} h_i\bigg(\frac{\gamma_j}{T} \bigg) \bigg) q^{\frac{i}{\nu}(\gamma_1+\dots+ \gamma_\nu)} f(\iota_{\underline{F}} \tilde\gamma ) e(Lc \cdot \tilde\gamma) \\
        & = \sum_{\gamma_1,\dots, \gamma_\nu} \prod_{j=1}^\nu \bigg( \prod_{i\in F_j} h_i\bigg(\frac{\gamma_j}{T} \bigg) \bigg) q^{\frac{i}{n} \sum_{j=1}^\nu |F_j|\gamma_j} f(\iota_{\underline{F}} \tilde \gamma ) 
         =C_{\underline{F}}^{(q)}(f,T). 
    \end{split}\end{equation}
    We want to apply Proposition~\ref{Prop4.2} to $f_{\underline F}$, with $n$ replaced by $\nu$. By definition of $f_{\underline{F}}$, the function playing the role of $\phi$ in~\eqref{30mar.1} is $\phi_{\underline{F}}(\cdot+Lc)$, and the shifted function appearing in Proposition~\ref{Prop4.2} is $$\phi_{\underline{F}}(\xi+ Lc+\tfrac{L}{\nu}\mathbf{1})
    = \phi_{\underline{F}}(\xi+ L(\tfrac{|F_j|}{n})_j)
    = \phi_{\underline{F}}^{(q)}(\xi).$$
    It remains to check that the support condition of Proposition~\ref{Prop4.2} is verified, namely that $\operatorname{supp}\phi_{\underline F}^{(q)} \subseteq \{\xi\in\mathbb R^\nu: \sum_{j=1}^\nu |\xi_j|\leq \sigma\}$. 
    If $\phi_{\underline F}^{(q)}(\xi)\neq 0$, then by definition $\xi_j=\sum_{\ell\in F_j} w_\ell$ for some $w\in \operatorname{supp} \phi^{(q)} \subseteq K(\sigma)$, and hence, 
    $$\sum_{j=1}^\nu|\xi_j|  \le\sum_{j=1}^\nu\sum_{\ell\in F_j}| w_\ell|  =\sum_{\ell=1}^n | w_\ell|\leq \sigma .$$
    Therefore, if $\omega(a)+\omega(b) \leq \nu$, the claim follows from Proposition~\ref{Prop4.2}. If instead $\nu < \omega(a)+\omega(b) \leq n$, the main term on the right-hand side is empty, since $a=\prod_{i\in\tilde{\mathcal A}}m_i$ and $b=\prod_{j\in\tilde{\mathcal B}}m_j$ force $|\tilde{\mathcal A}|\ge\omega(a)$ and $|\tilde{\mathcal B}|\ge\omega(b)$. In that case, Corollary~\ref{CorOmega>n} (applied to $f_{\underline{F}}$ with $n$ replaced by $\nu$) gives $$ C^{(q)}_{\underline F}(f,T)\ll\frac{T^{1-\delta/3}}{\sqrt{ab}}\log T\ll\frac{T}{\sqrt{ab}}(\log T)^{-n}\ll\frac{T}{\sqrt{ab}}\prod_{p\mid ab}\frac{\log p}{\log T}, $$
    since $\omega(a)+\omega(b)\le n$ implies $\prod_{p\mid ab}\frac{\log p}{\log T}\ge\big(\frac{\log 2}{\log T}\big)^{n}$.
\end{proof}

\begin{proof}[Proof of Theorem~\ref{MainTheorem}: the cases (ii) and (iii)]
    Most of the proof of Proposition~\ref{PropC_F} works for general $q$. In particular, arguing as in~\eqref{19nov.1}, one sees that for every $q\geq 1$ and every $\underline F=[F_1,\dots,F_\nu]\in\Pi_n$, we have $C^{(q)}_{\underline F}(f,T)=C^{(q)}_\nu(f_{\underline F},T)$, where $f_{\underline F}$ is as in~\eqref{19nov.2} and corresponds via~\eqref{30mar.1} to $\phi_{\underline F}(\cdot+Lc)$. By~\eqref{21april.1}, it follows that
    \begin{equation}\label{19nov.3}   
        R_n^{(q)}(f,T)=\sum_{\underline F\in\Pi_n}\mu(\underline F)\,C^{(q)}_\nu(f_{\underline F},T). 
    \end{equation}

    Fix a partition $\underline F\in\Pi_n$ with $\nu$ blocks. As in the proof of Proposition~\ref{PropC_F}, the function $\phi_{\underline F}(\cdot+Lc)$, which plays the role of $\phi$ for $f_{\underline F}$, satisfies~\eqref{K-supportCondition1} with the same $\sigma$ and $n$ replaced by $\nu$.

    In the case~(ii), i.e.\ $q=\frac ab$ with $\omega(a)+\omega(b)>n\ge\nu$, we apply Corollary~\ref{CorOmega>n} with $\nu$ in place of $n$ and obtain
    $$C_\nu^{(q)}(f_{\underline F},T)
    \ll \frac{T^{1-\delta/3}\log T}{\sqrt{ab}}
    \ll \frac{T^{1-\delta/4}}{\sqrt{ab}}.$$
    
    In the case~(iii) of irrational $q$, \eqref{K-supportConditionIrr2} holds with $\nu$ in place of $n$ since every pair $M,N$ with $\omega(MN)\leq\nu$ also satisfies $\omega(MN)\leq n$. 
    Proposition~\ref{Prop3.1++Irr} therefore gives
    $$ C_\nu^{(q)}(f_{\underline F},T)
    \ll \frac{T^{1-\delta/6}(\log T)^2}{\sqrt q}
    \ll \frac{T^{1-\delta/8}}{\sqrt q}. $$
    Summing over the finitely many partitions in~\eqref{19nov.3}
proves both claims.
\end{proof}

We are finally ready to perform the last step in the rational case. Essentially, this is an application of the M\"{o}bius inversion formula~\eqref{21april.1} to deduce an expression for $R_n^{(q)}(f,T)$ from the formula for $C_{\underline{F}}^{(q)}(f,T)$ given by Proposition~\ref{PropC_F}.
We then reorganize the sum over partitions $\underline F$ in~\eqref{21april.1} by grouping the blocks of $\underline F$ according to whether they involve prime factors of $a$, or $b$, or neither. The contribution of the last case is evaluated through the
combinatorial identity of Rudnick--Sarnak \cite[Theorem 4.1]{RS1},
which produces the sine-kernel determinant $W_c$.

Set
\begin{equation*}\begin{split}
        \phi_{\mathcal{A},\mathcal{B}}^{(q)}((w_\ell)_{\ell \in \mathcal{C}}) &:= \sum_{\substack{\bunderline{F}_{\mathcal A} \in \Pi(\mathcal A) \\ \bunderline{F}_{\mathcal B} \in \Pi(\mathcal B)}} \mu(\bunderline{F}_{\mathcal A}) \mu(\bunderline{F}_{\mathcal B}) \sum_{\substack{ (m_A)_{A\in \bunderline{F}_{\mathcal{A}}} \\ a=\prod_{A} m_A }} \prod_{A\in \bunderline{F}_{\mathcal{A}}} \frac{-\Lambda(m_A)}{\log T}
        \sum_{\substack{(m_B)_{B\in \bunderline{F}_{\mathcal{B}}} \\ b=\prod_{B} m_B }} \prod_{B\in \bunderline{F}_{\mathcal{B}}} \frac{-\Lambda(m_B)}{\log T}  \\ 
        & \times \iint_{\mathbb{R}^{|\mathcal{A}|+|\mathcal{B}|}} \prod_{A \in \bunderline{F}_{\mathcal{A}}} \delta \bigg( \frac{\log m_A}{\log T} + \sum_{\ell \in A} w_\ell \bigg) 
        \prod_{B \in \bunderline{F}_{\mathcal{B}}} \delta \bigg( \frac{\log m_B}{\log T} - \sum_{\ell \in B} w_\ell \bigg) \phi^{(q)}(w) dw_{\mathcal{A}} \, dw_{\mathcal{B}},
    \end{split}\end{equation*}
    and define
    \begin{equation}\label{23oct.1}
        \tilde f_c^{(q)}((x_\ell)_{\ell \in \mathcal C}) 
        =  \sum_{\substack{ (\mathcal{A}, \mathcal{B}, \mathcal {C}) \in \Pi^*_n \\ |\mathcal C|=c}} \int_{\mathbb R^c}   \delta\Big(\sum_{\ell\in \mathcal C} w_\ell\Big) \phi_{\mathcal{A},\mathcal{B}}^{(q)}((w_\ell)_{\ell \in \mathcal{C}}) e \Big(-\sum_{\ell \in \mathcal C} x_\ell w_\ell\Big) dw.
    \end{equation}
    In the degenerate case $c=0$, i.e. $\mathcal C=\emptyset$, the factor $\delta(\sum_{\ell \in \mathcal C} w_\ell)$ appearing above is to be interpreted as equal to 1, as there is no integration. In this case, the constraint $\sum_{j=1}^n w_j=-L$ is already implied by the $\delta$-functions in the
definition of $\phi^{(q)}_{\mathcal A,\mathcal B}$.

\begin{prop}\label{prop:5.2}
    Fix $\delta>0$, let $q=\frac{a}{b}\in \mathbb Q$ with $(a,b)=1$, $\omega(a)+\omega(b)\leq n$, as well as $ab \ll T^{\sigma}$, and $\phi$ satisfying Hypothesis~\ref{K-supportCondition}.
    We have
    \begin{equation*}
        R_n^{(q)}(f,T) 
        = \frac{N(T) k(\mathbf{h})}{\sqrt{ab}} 
        \sum_{c=0}^n  
        \int_{\mathbb R^{c}}
        W_c(x)\delta\Big( \frac{x_1+\dots+x_c}{c} \Big) \tilde{f}_c^{(q)}(x) dx
        + O \bigg( \frac{T}{\sqrt{ab}} \prod_{p|ab} \frac{\log p}{\log T} \bigg).
    \end{equation*}    
    Note that, in the degenerate term $c=0$, the $\delta$-function above is to be interpreted as equal to $1$.
\end{prop}

\begin{proof}
    By summing over all partitions $\underline F=[F_1, \dots, F_\nu] \in \Pi_n$ the statement of Proposition~\ref{PropC_F} against the M\"{o}bius function, in view of \eqref{21april.1} we obtain
    \begin{align*}
        R_n^{(q)}(f,T) 
        &= \frac{N(T) k(\mathbf{h})}{\sqrt{ab}} 
        \sum_{\underline F \in \Pi_n} \mu(\underline F) \sum_{\substack{ (\tilde {\mathcal{A}}, \tilde {\mathcal{B}}, \tilde{\mathcal C}) \in \Pi^*_{\nu}}}
        \sum_{\substack{ (m_i)_{i\in \tilde{\mathcal A}} \\ a=\prod_{i\in\tilde{\mathcal A}} m_i }} \prod_{i\in \tilde{\mathcal A}} \frac{-\Lambda(m_i)}{\log T}
        \sum_{\substack{(m_j)_{j\in \tilde{\mathcal B}} \\ b=\prod_{j\in\tilde{\mathcal B}} m_j }} \prod_{j\in \tilde{\mathcal B}} \frac{-\Lambda(m_j)}{\log T}  \\
        & \hspace{5cm} \times \sum_{u=0}^{\lfloor \frac12 |\tilde{\mathcal C}|\rfloor} 
        \sum_{(i_t,j_t)} \int_{\mathbb R^u} |y_1 \cdots y_u| \, \phi_{\underline{F}}^{(q)}( Z(y,m)) dy 
        + O (\mathcal E),
    \end{align*}
    where 
    $$\mathcal E := \frac{T}{\sqrt{ab}} \prod_{p|ab} \frac{\log p}{\log T}.$$
    We now exchange the order of summation and pull the sum over $(\tilde {\mathcal A},\tilde {\mathcal B}, \tilde {\mathcal{C}})$ out by replacing them by the unions
    $$\mathcal A = \bigcup_{i \in \tilde { \mathcal A}} F_i, \qquad  \mathcal B = \bigcup_{i \in \tilde { \mathcal B}} F_i \quad \text{ and } \quad \mathcal C = \bigcup_{i \in \tilde { \mathcal C}} F_i$$
    of the corresponding blocks. Thus, the resulting inner sum over partitions $\bunderline F$ ranges over those $\bunderline F\in\Pi_n$ each of whose blocks is contained in $\mathcal A$, $\mathcal B$ or $\mathcal C$, for fixed $(\mathcal A,\mathcal B,\mathcal C)\in\Pi^*_n$. We denote the resulting partitions of the respective parts by $\bunderline{F}_{\mathcal{A}} = [A_1, \dots, A_{\nu(\bunderline{F}_{\mathcal{A}})}]$, and analogously for $\mathcal{B}$ and $\mathcal{C}$. In doing so, we also rename the variables $(m_i)_{i \in \tilde {\mathcal A}}$ according to the parts in $\bunderline{F}_{\mathcal{A}}$ that they correspond to, as $(m_A)_{A \in \bunderline{F}_{\mathcal{A}}}$, and proceed analogously for $\mathcal{B}$. Note that the M\"obius function splits as
    \[ \mu(\bunderline F) = \mu(\bunderline{F}_{\mathcal{A}}) \mu(\bunderline{F}_{\mathcal{B}}) \mu(\bunderline{F}_{\mathcal{C}}). \]
    Note further that we have
    \begin{equation*}\begin{split}
        \phi_{\bunderline{F}}^{(q)}( Z(y,m))
        &= \int_{\mathbb{R}^n} \prod_{A \in \bunderline{F}_{\mathcal{A}}} \delta \bigg( \frac{\log m_A}{\log T} + \sum_{\ell \in A} w_\ell \bigg) 
        \prod_{B \in \bunderline{F}_{\mathcal{B}}} \delta \bigg( \frac{\log m_B}{\log T} - \sum_{\ell \in B} w_\ell \bigg) \\
        & \qquad \times \prod_{t = 1}^u \delta \Big( y_t + \sum_{\ell \in F_{i_t}} w_\ell \Big)  \prod_{t = 1}^u  \delta \Big( y_t - \sum_{\ell \in F_{j_t}} w_\ell \Big) \prod_{C} \delta \Big( \sum_{\ell \in C} w_\ell \Big) \phi^{(q)}(w) dw,
    \end{split}\end{equation*}
    where the last product ranges over blocks $C\in \bunderline{F}_{\mathcal{C}}$ not indexed by $(i_t,j_t)$. Pulling the integration over the variables $w_\ell$ with $\ell \in \mathcal{A} \cup \mathcal{B}$ to the inside, this is in turn
    \begin{equation*}\begin{split}
        = \int_{\mathbb{R}^{|\mathcal{C}|}}   &\prod_{\substack{t = 1 }}^u \delta \Big( y_t + \sum_{\ell \in F_{i_t}} w_\ell \Big)  \prod_{\substack{t = 1}}^u  \delta \Big( y_t - \sum_{\ell \in F_{j_t}} w_\ell \Big) \prod_C \delta \Big( \sum_{\ell \in C} w_\ell \Big) \times \\ &\iint_{\mathbb{R}^{|\mathcal{A}|+|\mathcal{B}|}} \prod_{A \in \bunderline{F}_{\mathcal{A}}} \delta \bigg( \frac{\log m_A}{\log T} + \sum_{\ell \in A} w_\ell \bigg) 
        \prod_{B \in \bunderline{F}_{\mathcal{B}}} \delta \bigg(  \frac{\log m_B}{\log T} - \sum_{\ell \in B} w_\ell \bigg) \phi^{(q)}(w) dw_{\mathcal{A}} \, dw_{\mathcal{B}} \, dw_{\mathcal{C}}.
    \end{split}\end{equation*}
    We therefore obtain
    \begin{align*}
        R_n^{(q)}(f,T) 
        &= \frac{N(T) k(\mathbf{h})}{\sqrt{ab}} 
        \sum_{\substack{ (\mathcal{A}, \mathcal{B}, \mathcal {C}) \in \Pi^*_n}}
        \sum_{\bunderline F_{\mathcal C} \in \Pi(\mathcal C)} \mu(\bunderline F_{\mathcal C}) \sum_{u=0}^{\lfloor\frac{1}{2}\nu(\bunderline{F}_{\mathcal C})\rfloor} 
        \sum_{(i_t,j_t)} \int_{\mathbb{R}^u} |y_1 \cdots y_u| \\ 
        & \times \int_{\mathbb R^{|\mathcal C|}} \prod_{t=1}^u \delta\Big( y_t + \sum_{\ell\in F_{i_t}}w_\ell \Big) \delta\Big( y_t - \sum_{\ell\in F_{j_t}}w_\ell \Big) \prod_C \delta \Big(\sum_{\ell\in C}w_\ell\Big) \phi_{\mathcal A, \mathcal B}^{(q)}\big((w_\ell)_{\ell\in \mathcal C}\big) dw_{\mathcal C} dy 
        + O (\mathcal E) .
    \end{align*}
    Integrating over the variables $y$, and denoting
    $$ C_{\bunderline{F}_{\mathcal C}} \big( (w_\ell)_{\ell\in \mathcal C}\big) := \sum_{u=0}^{\lfloor\frac{1}{2}\nu(\bunderline{F}_{\mathcal C})\rfloor} \sum_{\substack{(i_t,j_t) \\ 1\leq t \leq u}} \prod_{t=1}^u \Big|\sum_{\ell\in F_{i_t}}w_\ell\Big| \prod_{t=1}^u \delta\Big(  \sum_{\ell\in F_{i_t}}w_\ell + \sum_{\ell\in F_{j_t}}w_\ell \Big)  \prod_C \delta \Big(\sum_{\ell\in C} w_\ell\Big) ,$$    
    where the last product ranges over the blocks $C\in \bunderline{F}_{\mathcal{C}}$ not used in the pairs $(i_t,j_t)$, this yields
    \begin{align*}
        R_n^{(q)}(f,T) 
        &= \frac{N(T) k(\mathbf{h})}{\sqrt{ab}} 
        \sum_{\substack{ (\mathcal{A}, \mathcal{B}, \mathcal {C}) \in \Pi^*_n}}
        \sum_{\bunderline F_{\mathcal C} \in \Pi(\mathcal C)} \mu(\bunderline F_{\mathcal C})  
        \int_{\mathbb R^{|\mathcal C|}}
        C_{\bunderline{F}_{\mathcal C}} \big( (w_\ell)_{\ell\in \mathcal C}\big)\phi_{\mathcal A, \mathcal B}^{(q)}\big((w_\ell)_{\ell\in \mathcal C}\big) dw_{\mathcal C}
        + O (\mathcal E) .
    \end{align*}
    We now employ Theorem 4.1 from Rudnick--Sarnak \cite{RS1} in the form
    $$ \sum_{\bunderline F_{\mathcal C} \in \Pi(\mathcal C)} \mu(\bunderline F_{\mathcal C}) C_{\bunderline{F}_{\mathcal C}} \big( (w_\ell)_{\ell\in \mathcal C}\big)
    = \widehat W_{|\mathcal C|}\big( (w_\ell)_{\ell\in \mathcal C}\big) $$
    where $W_n$ is the $n$-dimensional sine-kernel determinant. We note that the theorem applies since $\sum_{\ell\in \mathcal C}|w_\ell|\leq \sigma <2$ on the support of $\phi^{(q)}_{\mathcal A,\mathcal B}$, and we then obtain
    \begin{align*}
        R_n^{(q)}(f,T) 
        &= \frac{N(T) k(\mathbf{h})}{\sqrt{ab}} 
        \sum_{c=0}^n  
        \int_{\mathbb R^{c}}
        \widehat{W}_c(w) \phi_c^{(q)}(w) dw
        + O (\mathcal E),
    \end{align*}
    where $w=(w_\ell)_{\ell=1}^c$ and
    \begin{align*}
        \phi_c^{(q)}(w) 
        = \sum_{\substack{ (\mathcal{A}, \mathcal{B}, \mathcal {C}) \in \Pi^*_n \\ |\mathcal C|=c}}  
        \phi_{\mathcal A, \mathcal B}^{(q)}(w) .
    \end{align*}
    The claim follows by an application of Parseval's identity, since, with $\delta_+(x) := \delta( \tfrac{1}{c} \sum_{j=1}^c x_j)$,
    \begin{align*} 
    \widehat W_c(w) 
    = \delta\Big(\sum_j w_j\Big) \widehat{W_c\delta_+}(w)
    \end{align*}
    which implies
    \begin{align*}
        R_n^{(q)}(f,T) 
        &= \frac{N(T) k(\mathbf{h})}{\sqrt{ab}} 
        \sum_{c=0}^n  
        \int_{\mathbb R^{c}}
        W_c(x)\delta_+(x) \tilde f_c^{(q)}(x) dx
        + O (\mathcal E),
    \end{align*}
    with $\tilde f_c^{(q)}(x)$ as in~\eqref{23oct.1}.
\end{proof}

Now we show that $\tilde f_c^{(q)}$, defined in \eqref{23oct.1} through the
$\delta$-functions of the blocks, coincides with the function $f_c^{(q)}$
defined in \eqref{def:FinalFormulaf}, which is expressed directly in terms of $f$. Together with Proposition~\ref{prop:5.2}, the following result then proves case (i) of Theorem~\ref{MainTheorem}.

\begin{prop}
    Let $q=\frac{a}{b}\in \mathbb Q$ with $(a,b)=1$ and $\phi\in C_c^{\infty}(\mathbb R^n)$. For $0\leq c\leq n$, we have $f_c^{(q)} = \tilde f_c^{(q)}$, respectively defined in \eqref{def:FinalFormulaf} and in \eqref{23oct.1}.
\end{prop}

\begin{proof}
    We first assume $c\geq 1$; the case $c=0$ will be treated briefly at the end of the proof.
    Fix $(\mathcal A, \mathcal B, \mathcal C) \in \Pi^*_n$ with $|\mathcal C|=c \geq 1$ and $\bunderline{F}_{\mathcal A} \in \Pi(\mathcal A)$, $\bunderline{F}_{\mathcal B} \in \Pi(\mathcal B)$. The corresponding contribution (before weighting by the M\"obius function) to $\tilde f_c^{(q)}((x_\ell)_{\ell \in \mathcal C})$ is
    \begin{equation}\begin{split}\label{23nov.1}
        \mathcal I :&=  \int_{\mathbb R^n} \delta \Big(\sum_{\ell \in \mathcal C} w_\ell\Big)  \sum_{\substack{ (m_A)_{A\in \bunderline{F}_{\mathcal{A}}} \\ a=\prod_{A} m_A }} \prod_{A\in \bunderline{F}_{\mathcal{A}}} \frac{-\Lambda(m_A)}{\log T}
        \sum_{\substack{(m_B)_{B\in \bunderline{F}_{\mathcal{B}}} \\ b=\prod_{B} m_B }} \prod_{B\in \bunderline{F}_{\mathcal{B}}} \frac{-\Lambda(m_B)}{\log T} \\ 
        & \qquad \times \prod_{A \in \bunderline{F}_{\mathcal{A}}} \delta \bigg( \frac{\log m_A}{\log T} + \sum_{\ell \in A} w_\ell \bigg) 
        \prod_{B \in \bunderline{F}_{\mathcal{B}}} \delta \bigg( \frac{\log m_B}{\log T} - \sum_{\ell \in B} w_\ell \bigg) \phi^{(q)}(w) e \Big(-\sum_{\ell \in \mathcal C} x_\ell w_\ell\Big) dw.
    \end{split}\end{equation}
    Note that, on the support of the $\delta$-functions in the integrand above, we have 
    $$\delta \Big(\sum_{\ell \in \mathcal C} w_\ell\Big) = \delta \Big(\sum_{j=1}^n w_j+L\Big).$$
    Using
    $$\delta (v) = \int_{\mathbb R} e(\pm  y v) dy $$
    to rewrite the delta functions involving $m_A$ and $m_B$, \eqref{23nov.1} yields
    \begin{align*}
        \mathcal I&=  \int_{\mathbb R^n} \delta \Big(\sum_{j=1}^n w_j+L\Big)  \sum_{\substack{ (m_A)_{A\in \bunderline{F}_{\mathcal{A}}} \\ a=\prod_{A} m_A }} \prod_{A\in \bunderline{F}_{\mathcal{A}}} \frac{-\Lambda(m_A)}{\log T}
        \sum_{\substack{(m_B)_{B\in \bunderline{F}_{\mathcal{B}}} \\  b=\prod_{B} m_B }} \prod_{B\in \bunderline{F}_{\mathcal{B}}} \frac{-\Lambda(m_B)}{\log T} \\ 
        & \qquad \times \int_{\mathbb{R}^{\nu(\bunderline F_{\mathcal A})+\nu(\bunderline F_{\mathcal B})}} e \bigg( - \sum_{A\in \bunderline{F}_{\mathcal{A}}} y_A \Big( \frac{\log m_A}{\log T} + \sum_{\ell \in A} w_\ell \Big) + \sum_{B\in \bunderline{F}_{\mathcal{B}}} y_B \Big( \frac{\log m_B}{\log T} - \sum_{\ell \in B} w_\ell \Big) \bigg) dy_{\bunderline{F}_{\mathcal{A}}} dy_{\bunderline{F}_{\mathcal{B}}} \\
        &\hspace{300pt} \times \phi^{(q)}(w)  e \Big(-\sum_{\ell \in \mathcal C} x_\ell w_\ell\Big) dw \\
        &= \int_{\mathbb{R}^{\nu(\bunderline F_{\mathcal A})+\nu(\bunderline{F}_{\mathcal B})}} \bigconv_{A \in \bunderline{F}_{\mathcal A}} \Lambda_{y_A}(a) \bigconv_{B \in \bunderline{F}_{\mathcal B}} \Lambda_{-y_B}(b)  \int_{\mathbb R^n} \delta \Big(\sum_{j=1}^n w_j+L\Big) \\ 
        & \qquad \times \phi^{(q)}(w) e \bigg( - \sum_{A\in \bunderline{F}_{\mathcal{A}}} y_A \sum_{\ell \in A} w_\ell - \sum_{B\in \bunderline{F}_{\mathcal{B}}} y_B \sum_{\ell \in B} w_\ell -\sum_{\ell \in \mathcal C} x_\ell w_\ell \bigg)  dw \, dy_{\bunderline{F}_{\mathcal{A}}}dy_{\bunderline{F}_{\mathcal{B}}},
    \end{align*}
    since, by definition we have 
    $$ \bigconv_{A \in \bunderline{F}_{\mathcal A}} \Lambda_{y_A} (a)= \sum_{a= \prod_{A\in \bunderline{F}_{\mathcal A}} m_A} \prod_{A\in \bunderline{F}_{\mathcal A}} \frac{-\Lambda(m_A)}{\log T} e\Big(-y_A \frac{\log m_A}{\log T}\Big)
    $$
    and the analogous formula for the convolution over $B\in \bunderline{F}_B$.
    
    Moreover, by \eqref{30mar.1} with the change of variable $\xi_j = w_j + \frac Ln$, for $X\in\mathbb R^n$,
    $$ (fq^{(\cdot)})(X)=\int_{\mathbb R^n}\phi^{(q)}(w)\,\delta\Big(\sum_{j=1}^n w_j + L \Big) \,e\Big(-\sum_{j=1}^n X_j w_j\Big)dw ,$$
    which, for $X=\iota_{\bunderline F}(y,x)$, gives
    $$ \iota^*_{\bunderline F}(fq^{(\cdot)})(y,x)=\int_{\mathbb R^n}\phi^{(q)}(w)\,\delta\Big(\sum_{j=1}^n w_j + L \Big)\,
    e\Big(-\sum_{A \in \bunderline{F}_{\mathcal A}} y_A \sum_{\ell\in A} w_\ell
    -\sum_{B\in \bunderline{F}_{\mathcal B}} y_B \sum_{\ell\in B} w_\ell
    -\sum_{\ell\in\mathcal C} x_\ell w_\ell\Big)dw .$$
    We therefore obtain
    \begin{align*}
        \mathcal I&= \int_{\mathbb{R}^{\nu(\bunderline F_{\mathcal A})+\nu(\bunderline{F}_{\mathcal B})}} \bigconv_{A \in \bunderline{F}_{\mathcal A}} \Lambda_{y_A} (a)
        \bigconv_{B \in \bunderline{F}_{\mathcal B}} \Lambda_{-y_B} (b) \iota^*_{\bunderline F} (fq^{(\cdot)})(y,x)   dy_{\bunderline{F}_{\mathcal{A}}}dy_{\bunderline{F}_{\mathcal{B}}},
    \end{align*}
    which is the corresponding summand in~\eqref{def:FinalFormulaf}. Summing over $(\mathcal A,\mathcal B,\mathcal C)$, $\bunderline F_{\mathcal A}$, $\bunderline F_{\mathcal B}$ with weights $\mu(\bunderline F_{\mathcal A})\mu(\bunderline F_{\mathcal B})$ gives $\tilde f_c^{(q)}=f_c^{(q)}$.

    Finally, in the case $c=0$, the same computation applies with one modification only. 
    Here, $\mathcal C$ is empty, so the disjoint union $\mathcal A \cup \mathcal B$ gives $\{1,\dots,n\}$, and there are no variables $x$. By the normalization in the definition of $f_0^{(q)}$, we have $y_{A_1}=0$ for a fixed block $A_1$ of $\bunderline F_{\mathcal A}$ (or $y_{B_1}=0$ if $\mathcal A=\emptyset$, in which case the argument is the same). 
    Hence the contribution of $(\mathcal A,\mathcal B,\emptyset)$, $\bunderline F_{\mathcal A}$, $\bunderline F_{\mathcal B}$ to $f_0^{(q)}$ (before weighting by the M\"obius function) is
    \begin{equation*}
        \int_{\mathbb{R}^{\nu(\bunderline F_{\mathcal A})+\nu(\bunderline F_{\mathcal B})}}
        \bigconv_{A\in\bunderline F_{\mathcal A}}\Lambda_{y_A}(a)
        \bigconv_{B\in\bunderline F_{\mathcal B}}\Lambda_{-y_B}(b)\,
        \iota^*_{\bunderline F}(fq^{(\cdot)})(y)\,\delta(y_{A_1}) \, dy .
    \end{equation*}
    Inserting the formula for $\iota^*_{\bunderline F}(fq^{(\cdot)})$ and expanding the convolutions as above, integrating over $y_A$ (with $A\neq A_1$) and $y_B$ produces the $\delta$-factors 
    $$ \prod_{A\neq A_1} \delta \Big(\sum_{\ell\in A} w_\ell + \frac{\log m_A}{\log T}\Big) \prod_{B}\delta\Big( \sum_{\ell\in B} w_\ell - \frac{\log m_B}{\log T} \Big), $$
    while the factor $\delta(\sum_{j=1}^n w_j+L)$ is left. But noting that, on the support of the $\delta$-factors, we have
    $$ \delta\Big(\sum_{j=1}^n w_j + L\Big) = \delta\Big(\sum_{\ell\in A_1}w_\ell + \frac{\log m_{A_1}}{\log T}\Big),$$
    one sees that all the $\delta$-factors of the blocks appear. This gives exactly the corresponding contribution to $\tilde f_0^{(q)}$ and concludes the proof.
\end{proof}

\section{Special cases}\label{Section:SpecialCases}

\subsection{\texorpdfstring{The twisted pair correlation: comparison with \cite{FaG1}}{The twisted pair correlation: comparison with previous work}}\label{subsec:OldvsNew}   

In this section, we specialize Theorem~\ref{MainTheorem} to the case $n=2$, with $h_1=h_2=h$,
and $q=p^k\le T^{1-\delta/2}$ a prime power, and recover an integrated form of the twisted pair
correlation studied in~\cite{FaG1}.

The reader should note that in \cite{FaG1} the twist is only on one zero (say $q^{i\gamma_1}$), whereas here we use the symmetric twist $q^{i(\gamma_1+\gamma_2)/2}$.
However, since $q^{i\gamma_1}=q^{i(\gamma_1+\gamma_2)/2}e(\frac L2(\tilde\gamma_1-\tilde\gamma_2))$, the difference only affects the test function.
Up to replacing the sharp cutoff by smooth weights and removing the diagonal contribution $\gamma_1=\gamma_2$, the sums
$$\sum_{T\leq \gamma_1, \gamma_2 \leq 2T} q^{i\gamma_1}\, r(\tilde\gamma_1 - \tilde\gamma_2)$$
considered in~\cite[Conjecture~1.5]{FaG1} correspond to our $R_2^{(q)}(f,T)$ for
$$f(x)=r(x_1-x_2)\,e\big(\tfrac L2(x_1-x_2)\big),$$
where $\hat r\in C_c^\infty(\mathbb R)$.
One checks that $\phi^{(q)}(-\alpha-L,\alpha)=\hat r(\alpha)$; in other words, the variable $\alpha$
in~\cite{FaG1} is our $\xi_2$ on the hyperplane $\xi_1+\xi_2=-L$, with $\xi_1=-\alpha-L$. In this setting, Hypothesis~\ref{K-supportCondition} amounts to requiring that $\hat{r}$ is supported in the set where $|\alpha|+|\alpha+L|\le2-L-\delta$, which is essentially the range of \cite[Proposition 1.7]{FaG1}.

The main terms match as well. For $q=p^k$ and $f$ as above, only $c\in\{0,1\}$ contribute
in part (i) of Theorem~\ref{MainTheorem}, and a direct computation gives
$$ f_1^{(q)}(0)=-\frac{\Lambda(q)}{\log T}\big(\hat r(0)+\hat r(-L)\big), \qquad
f_0^{(q)}=\frac{\Lambda(q)}{\log T}\,r(0)+\Big(\frac{\log p}{\log T}\Big)^2\sum_{b=1}^{k-1}\hat r\Big(-\frac{b\log p}{\log T}\Big). $$
The term $r(0)$ above cancels with the diagonal $\gamma_1=\gamma_2$, by the case $n=1$ of Theorem~\ref{MainTheorem}, i.e. Landau's formula. 
Hence, we have
\begin{align*} 
    \sum_{\gamma_1,\gamma_2}h\Big(\frac{\gamma_1}{T}\Big)h\Big(\frac{\gamma_2}{T}\Big)\,q^{i\gamma_1}\,r(\tilde\gamma_1-\tilde\gamma_2)
    =-\frac{T}{2\pi}\frac{\Lambda(q)}{\sqrt q}\, k(\mathbf h) \bigg(\hat r(0)+\hat r(-L) - \frac{\log p}{\log T}& \sum_{b=1}^{k-1}\hat r\Big(-\frac{b\log p}{\log T} \Big)\bigg) \\
    &+O\Big(\frac{T\log p}{\sqrt q\,\log T}\Big). 
\end{align*}
This is~\cite[Proposition~1.7]{FaG1} integrated against $\hat r$. The first two terms are the
spikes of the twisted pair correlation function at $\alpha=0$ and $\alpha=-L$
(cf.~\cite[(7.9)]{FaG1}), and the sum over $b$ is the contribution of the function $r_2$,
while $r_1$ only contributes $O(\frac{\log p}{p\log T})$.

\subsection{\texorpdfstring{Proof of Corollary~\ref{cor:Smallab}}{Proof of the corollary}}

We consider the case $q=\frac{a}{b}$ with $(a,b)=1$ and spell out the main term in part (i) of Theorem~\ref{MainTheorem}. Each of the simplifications below costs a relative error $\ll\mathcal E :=\log ab/\log T$, which gives the claimed error term;
in particular, the claim yields an asymptotic formula only when $ab=T^{o(1)}$.

First, we note that the phases in $\Lambda_y$ and in $q^{(z)}$ can be replaced by $1$, at the cost of a relative error $\ll \mathcal E$. 
Moreover, for each prime $p$ dividing $a$, say $p^\alpha \,\|\, a$, only one block survives: splitting $p^\alpha$ over $k$ blocks costs an extra factor
$O((\frac{\log p^\alpha}{\log T})^{k-1})$. 
As a consequence, only the partitions with $\nu(\bunderline F_{\mathcal A})=\omega(a)$ contribute to the main term, and for these we have
$$\bigconv_{A\in\bunderline F_{\mathcal A}}\Lambda_{0}(a)=\Big(\frac{-1}{\log T}\Big)^{\omega(a)}\omega(a)!\prod_{p\mid a}\log p,$$
where $\omega(a)!$ counts the ways of assigning the prime powers $p^{\alpha}\,\|\,a$ to the blocks;
in particular, the exponents $\alpha$ play no role.
The same holds for $b$. 
Up to a relative error $\ll \mathcal E$, we can therefore rewrite the main term of Theorem~\ref{MainTheorem} as
\begin{align*}
    \frac{N(T)k(\mathbf h)}{\sqrt{ab}}\prod_{p\mid ab}\frac{\log p}{\log T} (-1)^{r}\,\omega(a)! \,  \omega(b)!\sum_{c=0}^{n-r}&\
    \sum_{\substack{(\mathcal A,\mathcal B,\mathcal C)\in\Pi^*_n\\ |\mathcal C|=c}}\
    \sum_{\substack{\bunderline F_{\mathcal A}\in\Pi(\mathcal A),\ \nu(\bunderline F_{\mathcal A})=\omega(a)\\ \bunderline F_{\mathcal B}\in\Pi(\mathcal B),\ \nu(\bunderline F_{\mathcal B})=\omega(b)}} \mu(\bunderline F_{\mathcal A})\,\mu(\bunderline F_{\mathcal B}) \\
    &\times\int_{\mathbb R^c}\int_{\mathbb R^{r}} f\big(z(y,x)\big)\,W_c(x)\,
\delta\Big(\frac{x_1+\dots+x_c}{c}\Big)\,dy\,dx,
\end{align*}
where $r:=\omega(ab)=\omega(a)+\omega(b)$.

In the expression above, the integrand only depends on $\bunderline G:=\bunderline F_{\mathcal A}\cup\bunderline F_{\mathcal B}$,
which is a partition of $\mathcal A\cup\mathcal B$ into $r$ blocks, and
$\mu(\bunderline F_{\mathcal A})\mu(\bunderline F_{\mathcal B})=\mu(\bunderline G)$.
Since each such $\bunderline G$ arises $\binom{r}{\omega(a)}$ times, up to a relative error $\ll\mathcal E$ the main term equals
\begin{align*}
    \frac{N(T)k(\mathbf h)}{\sqrt{ab}}\prod_{p\mid ab}\frac{\log p}{\log T}\,
    (-1)^{r}\,r!\sum_{c=0}^{n-r} & \sum_{\substack{\mathcal C \subseteq \{1,\dots,n\} \\ |\mathcal C|=c}}\
    \sum_{\substack{\bunderline G\in\Pi(\{1,\dots,n\}\setminus\mathcal C)\\ \nu(\bunderline G)=r}}\mu(\bunderline G) \\
    &\times\int_{\mathbb R^c}\int_{\mathbb R^r}f\big(z(y,x)\big)\,W_c(x)\,
    \delta\Big(\frac{x_1+\dots+x_c}{c}\Big)\,dy\,dx,
\end{align*}
where $z(y,x)$ has coordinates $y_G$ on each block $G\in\bunderline G$ and $x_\ell$ for $\ell\in\mathcal C$.

Finally, for symmetric $\phi$, the integral only depends on the sizes $n_1,\dots,n_r$ of the blocks
of $\bunderline G$. The claim then follows by counting the choices of $\mathcal C$ and $\bunderline G$ with assigned sizes.

\subsection{\texorpdfstring{Proof of Corollary~\ref{cor:absquarefree}}{Proof of the corollary}}

Since $a=p$ is prime and $b=1$, only the terms with $\mathcal B=\emptyset$ and with
$\mathcal A=\{1,\dots,n\}\setminus\mathcal C$ forming a single block (associated to $p$) contribute;
for these, $\mu([\mathcal A])=(-1)^{n-c-1}(n-c-1)!$.

On the support of the $\delta$-factor we have
\begin{equation*} 
    \Lambda_y(p)\,q^{(z(y,x))}
    =-\frac{\log p}{\log T}\,e(-Ly)\,e\Big( \frac{L}{n}\Big( (n-c)y + \sum_{\ell\in\mathcal C} x_\ell \Big)\Big)
    =-\frac{\log p}{\log T}\,e\Big(-\frac{cL}{n}y\Big). 
\end{equation*}
By symmetry of $\phi$, the $\binom nc$ choices of $\mathcal C$ contribute equally, and $\binom nc(n-c-1)!=\frac{n!}{c!\,(n-c)}$; the term $c=0$ corresponds to the evaluation at $y=0$.
The claim then follows from part (i) of Theorem~\ref{MainTheorem}.

\bibliography{lit}
\bibliographystyle{alpha}

\end{document}